\documentclass[11pt,reqno]{amsart}
\usepackage{graphicx, fullpage,bbm, subfigure}
\usepackage{amssymb, amsmath, amsthm,tikz, bm,bbm}
\usepackage{epstopdf,enumitem,esint}
\usepackage{verbatim,mathabx}
\usepackage{xcolor,mathrsfs,mathtools,stmaryrd,microtype}
\usepackage[T1]{fontenc}
\usepackage[utf8]{inputenc}
\usepackage{hyperref}
\newcommand{\be}{\begin{equation} }
\newcommand{\ee}{\end{equation}}
\newcommand{\bse}{\begin{subequations}}
\newcommand{\ese}{\end{subequations}}

\newcommand{\mr}{\mathbb{R}}
\newcommand{\m}{\mathbb}

\theoremstyle{plain}
\newtheorem{theorem}{Theorem}[section]

\newtheorem{lemma}{Lemma}[section]

\newtheorem{definition}{Definition}[section]
\newtheorem{remark}{Remark}[section]
\allowdisplaybreaks[4]
\theoremstyle{definition}
\theoremstyle{remark}

\numberwithin{equation}{section}

\title[Modulational instability in the Boussinesq `abcd' system]{Modulational instability in the Boussinesq `abcd' system}

\author[L. Fan]{Lili Fan*}
\address[Lili Fan]{ School of Mathematics and Statistics,
Henan Normal University, Xinxiang 453007, China}
\email{fanlily89@126.com, fanlili@htu.edu.cn, (corresponding author)}
\author[C. Fan]{Chenxiao Fan}
\address[Chenxiao Fan]{School of Mathematics and Statistics,
Henan Normal University, Xinxiang 453007, China}
\email{fanchxyz@163.com}
\author[J. Yang]{Jiahao Yang}
\address[Jiahao Yang]{ School of Mathematics and Statistics,
Henan Normal University, Xinxiang 453007, China}
\email{yangjh01x@163.com}
\date{}

\begin{document}

\begin{abstract}
This paper is concerned with the spectral stability of small-amplitude periodic traveling waves for the Boussinesq `abcd' system with $a = c < 0$ and $b = d > 0$. More precisely, we investigate the $L^2(\mr)\times L^2(\mr)$-spectrum of the associated linearized operator--a matrix integro-differential operator with periodic coefficients--in a neighborhood of the origin in the spectral plane. Applying spectral perturbation theory, we obtain a modulational instability index depending on both the parameter $b$ and the wave number of the underlying wave. It is shown that sufficiently small periodic traveling waves are modulationally unstable when the wave number exceeds a critical value, whereas waves with subcritical wave number are spectrally stable to long-wavelength perturbations.
%A family of small-amplitude periodic traveling wave solutions for this model is constructed and a parameterization of these waves is provided. Employing Floquet-Bloch theory, perturbation theory, and spectral analysis, are established, and demonstrate that a sufficiently small periodic traveling wave of the Boussinesq `abc' system equation is spectrally stable to long wavelength perturbations when the modulational instability index is negative.
\end{abstract}

\thispagestyle{empty}
\maketitle

\setcounter{tocdepth}{1}
%\tableofcontents


%\vskip 0.2cm

\section{Introduction}
Water wave models have long served as fundamental tools for understanding various nonlinear dispersive phenomena in fluid mechanics, oceanography, and related physical systems. These models are important in understanding the formation, stability, and evolution of waves. In this paper, we focus on the following Boussinesq `abcd' system
\begin{equation}\label{1.1}
\begin{cases}
\eta_t + u_x + (\eta u)_x + a u_{xxx} - b \eta_{xxt} = 0, \\
u_t + \eta_x + u u_x + c \eta_{xxx} - d u_{xxt} = 0,
\end{cases}
\end{equation}
where the quantity $\eta$ is the vertical deviation of the free surface from its rest position, $u$ represents the horizontal velocity field, and $a, b, c, d$ are modeling parameters satisfying certain physical constraints. This system was first formally derived by Bona-Chen-Saut in \cite{Bona2} as first-order approximations to the Euler equations, capturing the dynamics of small-amplitude long waves on the surface of an ideal fluid under gravity.

In \cite{Bona2,Bona3}, the authors explored in detail the role of the parameters $a, b, c, d$ in the actual fluid models, arguing that only those models of the form \eqref{1.1} that are linearly and nonlinearly well-posed are physically relevant, where the reader can gain further insight into the precise conditions under which the well-posedness theorems hold. As also reported in \cite{Bona2}, several notable specializations arise for specific parameter values of $a, b, c, d$, among which are the classical Boussinesq system \cite{Amick}, Kaup system \cite{Sachs}, Bona-Smith system\cite{Bona4}, coupled Benjamin-Bona-Mahony (BBM) system, coupled Korteweg-de Vries (KdV) system, coupled mixed Korteweg-de Vries-Benjamin-Bona-Mahony systems.

%Systems of the form \eqref{1.1} have been the subject of intensive investigation over the last decade. In particular, the role of the parameters \(a, b, c, d\) in the actual fluid models has been explored in great detail in the original paper \cite{5} and later in \cite{6}. It was argued that only models in the form \eqref{1.1}, for which one has linear and nonlinear well-posedness are physically relevant. We refer the reader to these two papers for further discussion and some precise conditions, under which one has such well-posedness theorems.
Over recent decades, the Boussinesq system \eqref{1.1} has received considerable attention, particularly in the study of traveling waves. Regarding the existence of traveling wave solutions, encompassing both solitary and periodic traveling waves, the reader is referred to \cite{Bao,Chen4,Chen1,ChenR3} and the references therein for a detailed account. The stability of these waves, once established, is of considerable interest and necessarily involves the Hamiltonian form of \eqref{1.1}. Indeed, it was noted in \cite{Chen2} that if $b = d$, the functional
\[
H(\eta, u) = \int \left( -c\eta_x^2 - a u_x^2 + \eta^2 + (1+\eta)u^2 \right) dx
\]
serves as a Hamiltonian, and is positive definite only if $a, c < 0$. In light of the above, it is natural to consider the case $b = d$ and $a, c< 0$. The existence and stability of solitary waves in the regime $b = d, a, c < 0,ac > b^2$
were established in \cite{Chen2}, and later extended to the case $b = d > 0, a,c < 0$ by the same authors in \cite{Chen3}. Subsequently, Hakkaev, Stanislavova and Stefanov \cite{HSS} investigated the spectral stability of solitary waves for system \eqref{1.1} with $a = c < 0$ and $b = d > 0$ under the additional restrictions $a + b = 0$ or $a + b = \frac1 6$. These same parametric conditions were also adopted in \cite{Moraes} to study the existence and orbital stability of periodic traveling wave solutions of the form $(\eta(x - m t), u(x - m t))$ with $u = B\eta$, where $m\in\mr$ denotes the wave speed and $B$ is a convenient constant, in the periodic function space. In the present paper, we consider the modulational instability of small-amplitude periodic traveling waves for system \eqref{1.1} with $a = c < 0$ and $b = d > 0$ but without imposing the conditions $a + b = 0$ or $a + b = \frac1 6$. That is, the Boussinesq system under consideration is
\begin{equation}\label{2.1}
\begin{cases}
\eta_t + u_x + (\eta u)_x + a u_{xxx} - b \eta_{xxt} = 0, \\
u_t + \eta_x + u u_x + a \eta_{xxx} - b u_{xxt} = 0.
\end{cases}
\end{equation}

Modulational instability, also known as Benjamin-Feir instability, is an important and classic problem in the study of periodic traveling waves, concerning whether these waves remain stable or become unstable under long-wave perturbations. This problem dates back to the 1960s, when Benjamin and Feir \cite{Benjamin1, Benjamin2} discovered that small-amplitude spatially periodic Stokes waves are unstable under long-wave perturbations. However, for Stokes waves, Bridges and Mielke \cite{Bridges} first rigorously proved the modulational instability in the case of finite water depth in 1995, followed by Nguyen and Strauss \cite{Nguyen} in 2020 for the case of infinite water depth. In recent years, Berti et al. successively provided a complete description of the figure-8 distribution of unstable eigenvalues in the deep-water, finite-depth, and critical-depth settings in \cite{Berti1, Berti2, Berti3}, respectively. In addition to the aforementioned Stokes waves, modulational instability has also been observed in the Whitham equation \cite{Hur1}, the generalized KdV equation \cite{Bronski,ma2024}, the general BBM and the regularized Boussinesq types equations \cite{Haragus,Hur2}, the Novikov equation \cite{Ehrman1}, the $b$-family equation \cite{Fan}, and the full-dispersion shallow water model \cite{Hur4}.

This work is devoted to the study of modulational instability, as well as spectral stability, of small-amplitude periodic traveling waves in the Boussinesq system \eqref{2.1}. Our main result is as follows.
\begin{theorem}[Modulational Instability vs. Spectral Stability]\label{the1}
For any $\kappa>0$ and parameters satisfying $b^2 m^2 - a^2 \neq 0$, $a = c < 0$, $b =d > 0$, and $a + b \neq 0$, a sufficiently small \( 2\pi/\kappa \)-periodic traveling wave solution of the Boussinesq "abcd" system \eqref{1.1}, as constructed in Lemma \ref{le2.1},  is modulationally unstable provided that $\kappa^2>3/b$, while it is spectrally stable if $\kappa^2 < 3/b$.
\end{theorem}

In fact, system \eqref{2.1} can be viewed as the coupled BBM system mentioned in \cite{Bona2} with the dispersive term
$u_{xxx}$.  A natural comparison can therefore be made between the results of Theorem \ref{the1} and those of \cite[Corollary 4.1]{Hur2} for the single BBM equation, in which the dispersive term is absent. The critical wave number threshold for
modulational instability in Theorem \ref{the1} agrees with that of the BBM equation for $b=1$. However, the spectral stability threshold for the BBM equation is $2\sqrt{3/5}$, which is smaller than $\sqrt{3}$. Our results also agree completely with those for the Novikov equation \cite{Ehrman1} for $b=1$. This indicates that such instability is closely related to the balance between higher-order dispersive and nonlinear effects. Indeed, modulational instability is not present in all dispersive models; it is absent, for instance, in the KdV equation \cite{Johnson1}, the Camassa-Holm and Degasperis-Procesi equations \cite{Fan}, and the Euler-Poisson system \cite{noble2023}.

The remainder of this paper is structured as follows. In Section 2, utilizing the implicit function theorem and the Lyapunov-Schmidt reduction, we establish the existence of a family of small-amplitude periodic traveling waves for \eqref{2.1} and provide a parameterized representation of these waves. In Section 3, based on the linearization of equation \eqref{2.1} about the obtained periodic traveling waves, we set up the spectral stability problem and present the results of the Bloch wave decomposition. In Section 4, we determine the spectrum of the unperturbed operator. In Section 5, via a perturbation argument and by locating the spectrum of the operator resulting from the Bloch wave decomposition, we derive a modulational instability index depending on the parameter $b$ and the wave number, culminating in our proof of Theorem \ref{the1}.
\subsection{Notations}
For \( p \) in the range \([1, \infty]\), let \( L^p(\mathbb{R}) \) consist of real or complex valued, Lebesgue measurable functions over \(\mathbb{R}\) such that
\[
\|v\|_{L^p(\mathbb{R})} := \left( \frac{1}{\sqrt{2\pi}} \int_{-\infty}^{\infty} |v(x)|^p dx \right)^{1/p} \quad \text{if} \quad p < \infty,
\]
and \(\|v\|_{L^\infty(\mathbb{R})} := \text{ess sup}_{x \in \mathbb{R}} |v(x)| < \infty\) if \( p = \infty\).

For \( v \in L^1(\mathbb{R}) \), the Fourier transform of \( v \) is written \(\hat{v}\) and defined by
\[
\hat{v}(\kappa) = \frac{1}{\sqrt{2\pi}} \int_{-\infty}^{\infty} v(x)e^{-i\kappa x} dx.
\]
If \( v \in L^2(\mathbb{R}) \), then the Parseval theorem asserts that \(\|\hat{v}\|_{L^2(\mathbb{R})} = \|v\|_{L^2(\mathbb{R})}\). For \( s \in \mathbb{R} \), let \( H^s(\mathbb{R}) \) consist of tempered distributions such that
\[
\|v\|_{H^s(\mathbb{R})} := \left( \int_{-\infty}^\infty (1 + |\kappa|^2)^s |\hat{v}(\kappa)|^2 d\kappa \right)^{1/2} < \infty.
\]
Let \( H^\infty(\mathbb{R}) = \bigcap_{s \in \mathbb{R}} H^s(\mathbb{R}). \)

Let \( \mathbb{T} \) denote the unit circle in \( \mathbb{C} \). We identify functions over \( \mathbb{T} \) with \( 2\pi \) periodic functions over \( \mathbb{R} \) via \( \nu(e^{iz}) = V(z) \) and, for simplicity of notation, we write \( \nu(z) \) rather than \( \nu(e^{iz}) \). For \( p \in [1, \infty] \), let \( L^p(\mathbb{T}) \) consist of real or complex valued, Lebesgue measurable, and \( 2\pi \) periodic functions over \( \mathbb{R} \) such that
\[
\| \nu \|_{L^p(\mathbb{T})} := \left( \frac{1}{2\pi} \int_{-\pi}^{\pi} |\nu(z)|^p dz \right)^{1/p} < \infty \quad \text{if} \quad p < \infty,
\]
and \( \|\nu\|_{L^\infty(\mathbb{T})} := \operatorname{ess sup}_{-\pi < z \leq \pi} |\nu(z)| < \infty \) if \( p = \infty \). Let \( H^1(\mathbb{T}) \) consist of \( L^2(\mathbb{T}) \) functions whose derivatives are in \( L^2(\mathbb{T}) \). Let \( H^\infty(\mathbb{T}) = \bigcap_{k=0}^\infty H^k(\mathbb{T}) \).

For \( \nu \in L^1(\mathbb{T}) \), the Fourier series of \( \nu \) is defined by
\[
\sum_{n \in \mathbb{Z}} \hat{\nu}(n)e^{inz}, \quad \text{where} \quad \hat{\nu}(n) = \frac{1}{2\pi} \int_{-\pi}^{\pi} \nu(z)e^{-inz} dz.
\]
If \( v \in L^2(\mathbb{T}) \), then its Fourier series converges to \( v \) pointwise almost everywhere. We define the \( L^2(\mathbb{T}) \) inner product as
\[
\langle v_1, v_2 \rangle_{L^2(\mathbb{T})} = \frac{1}{2\pi} \int_{-\pi}^{\pi} v_1(z) v_2^*(z) dz = \sum_{n \in \mathbb{Z}} \hat{v}_1(n) \hat{v}_2^*(n).
\]
Here and elsewhere, the asterisk means complex conjugation. The latter equality follows from the Parseval theorem.

We extend the above to product spaces in the usual manner. In particular, we define the Fourier series as \(\begin{pmatrix} \xi \\ v \end{pmatrix} \sim \sum\limits_{n \in \mathbb{Z}} \begin{pmatrix} \hat{\xi}(n) \\ \hat{v}(n) \end{pmatrix} e^{inz},\) and the \( L^2(\mathbb{T}) \times L^2(\mathbb{T}) \) inner product as
\[
\left\langle \begin{pmatrix} \xi_1 \\ \nu_1 \end{pmatrix}, \begin{pmatrix} \xi_2 \\ \nu_2 \end{pmatrix} \right\rangle_{L^2(\mathbb{T}) \times L^2(\mathbb{T})} = \langle \xi_1, \xi_2 \rangle_{L^2(\mathbb{T})} + \langle \nu_1, \nu_2 \rangle_{L^2(\mathbb{T})}.
\]
Moreover, the commutator of two operators acting on a Hilbert space is defined by the following
\[
[F, G] := F \circ G - G \circ F.
\]
\section{Sufficiently small and periodic traveling waves}\label{sec expression}
Denoting \(\mathbf{u} := \binom{\eta}{u}\), we now consider the traveling wave solution of system \eqref{2.1} in the form \( \mathbf{u}(x - m t) := \begin{pmatrix} \eta(x - m t) \\ u(x - m t) \end{pmatrix},
\)
%\[\eta(x, t) = \eta(x - mt) \quad and \quad u(x, t) = u(x - mt),\]
where $m>0$ is the speed of propagation, and \(\eta, u\) satisfy the ODE system
\begin{equation*}
\begin{cases}
-m \eta' + u' + (\eta u)' + a u''' + b m \eta''' = 0, \\
-m u' + \eta' + \frac{1}{2}(u^2)' + a \eta''' + b m u''' = 0.
\end{cases}
\end{equation*}
Integrating this system once, we obtain the second order ODE system
\begin{equation}\label{2.2}
\begin{cases}
-m \eta + u + \eta u + a u_{xx} + b m \eta_{xx} = (1 - m^2) d_1, \\
-m u + \eta + \frac{1}{2} u^2 + a \eta_{xx} + b m u_{xx} = (1 - m^2) d_2,
\end{cases}
\end{equation}
for some constants \(d_1, d_2 \in \mathbb{R} \). Let $\eta$ and $u$ be functions of $x$ that are \( 2\pi/\kappa \)-periodic with wave number \( \kappa > 0 \). By abuse of notation, we write \( \eta(z) := \eta(x) \) and \( u(z) := u(x) \) with \( z = \kappa x \). Then \( \eta(z), u(z) \) are \( 2\pi \)-periodic functions of \( z \), satisfying
\begin{equation}\label{2.3}
\begin{cases}
-m \eta + u + \eta u + a \kappa^2 u_{zz} + b \kappa^2 m \eta_{zz} = (1 - m^2) d_1, \\
-m u + \eta + \frac{1}{2} u^2 + a \kappa^2 \eta_{zz} + b \kappa^2 m u_{zz} = (1 - m^2) d_2.
\end{cases}
\end{equation}
Since \eqref{2.2} lacks scaling and Galilean invariance, we cannot directly assume that \( \kappa = 1 \) and that $d_1$ or $d_2 = 0$.

Denote \( \mathbf{f} : H^2(\m{T}) \times H^2(\m{T}) \times \mathbb{R}^+ \times \mathbb{R}^+ \times \mathbb{R}^- \times \mathbb{R}^+ \times \mathbb{R} \times \mathbb{R} \to L^2(\m{T}) \times L^2(\m{T}) \) as
\begin{equation}\label{2.4}
\mathbf{f}(\mathbf{u}, m; \kappa, a, b, d_1, d_2) =
\begin{pmatrix}
-m\eta + u + \eta u + a\kappa^2 u_{zz} + b\kappa^2 m\eta_{zz} - (1 - m^2)d_1 \\
-mu + \eta + \frac {1}{2} u^2 + a\kappa^2 \eta_{zz} + b\kappa^2 m u_{zz} - (1 - m^2)d_2
\end{pmatrix}.
\end{equation}
We seek a non-constant $2\pi$-periodic solution \( \mathbf{u} \in H^2(\mathbb{T}) \times H^2(\mathbb{T}) \) of
%For \( \kappa > 0, a < 0, b > 0, d_1, d_2 \in \mathbb{R} \), we look for a solution \( \mathbf{u} \in H^2(\mathbb{T}) \times H^2(\mathbb{T}), m > 0 \) to the equation
\begin{equation}\label{2.5}
\mathbf{f}(\mathbf{u}, m; \kappa, a, b, d_1, d_2) = \mathbf{0}.
\end{equation}
Note that \eqref{2.3} remains invariant under \( z \mapsto z + z_0\text{ and } z \mapsto -z\), for any $z_0\in\mr$. Hence, we may assume that $\eta$ and $u$ are even.

Assuming that \( \mathbf{u} \in H^2(\m{T}) \times H^2(\m{T}) \) satisfy system \eqref{2.3}, then we obtain
%Since \( \eta, u \in H^2(\mathbb{T}) \) are the solutions to system \eqref{2.3}, it is straightforward to determine from system \eqref{2.3} if and only if $b^2 m^2 - a^2 \neq 0 $ the value of
\begin{equation}\label{eq:eta_prime_u_prime}
\mathbf{u}_{zz} =
\begin{pmatrix}
\frac{bm((1-m^2)d_1 + m\eta - u - \eta u)-a((1-m^2)d_2 + mu - \eta -\frac{1}{2}u^2)}{\kappa^2(b^2 m^2 - a^2)}\\
\frac {bm((1-m^2)d_2 + mu - \eta -\frac{1}{2}u^2)-a((1-m^2)d_1 + m\eta - u - \eta u)}{\kappa^2(b^2 m^2 - a^2)}
\end{pmatrix}.
\end{equation}
%\eta_{zz} &= \frac{bm((1-m^2)d_1 + m\eta - u - \eta u)-a((1-m^2)d_2 + mu - \eta -\frac{1}{2}u^2)}{\kappa^2(b^2 m^2 - a^2)},
%\label{eq:eta_prime} \\
%\intertext{and}
%u_{zz} &= \frac {bm((1-m^2)d_2 + mu - \eta -\frac{1}{2}u^2)-a((1-m^2)d_1 + m\eta - u - \eta u)}{\kappa^2(b^2 m^2 - a^2)}.
%\label{eq:u_prime}
%\end{align}
For $b^2 m^2 - a^2 \neq 0$, the right-hand sides of \eqref{eq:eta_prime_u_prime} belong to \(H^2(\m{T}) \times H^2(\m{T})\), which implies that \( \eta_{zz}, u_{zz} \in H^2(\mathbb{T}) \). Consequently, by the Sobolev inequality and a bootstrap argument, it follows that the solutions \( \mathbf{u}\in H^2(\mathbb{T}) \) of \eqref{2.3} necessarily satisfy \( \mathbf{u}\in H^\infty(\mathbb{T}) \).
%At this point, it is clear that the latter equation of \eqref{eq:eta_prime} and \eqref{eq:u_prime} belongs to \(H^2(\mathbb{T}) \). In other words \( \eta'', u'' \in H^2(\mathbb{T}) \). Hence, by the Sobolev inequality and a bootstrap argument, it follows that solutions \( \eta, u \in H^2(\mathbb{T}) \) solve \eqref{2.3} necessarily satisfy \( \eta, \, u \in H^\infty(\mathbb{T}) \).

For any $m>0$ and sufficiently small $|d_1|$, $|d_2|$, we note that
\begin{equation}\label{2.9}
\begin{aligned}
\eta_0(m; \kappa, d_1, d_2) &= d_1 m + d_2 + O\big((d_1 + d_2)^2\big), \\
u_0(m; \kappa, d_1, d_2) &= d_1 + d_2 m + O\big((d_1 + d_2)^2\big)
\end{aligned}
\end{equation}
form a constant solution to \eqref{2.4} and \eqref{2.5}. Let \( \mathbf{u}_0 = \binom{\eta_0}{u_0}(m; \kappa, d_1, d_2 ) \). By the implicit function theorem, if nonconstant solutions bifurcate from \( \mathbf{u} = \mathbf{u}_0 \) for some \( m = m_0 \), then for \(\partial_\mathbf{u} \mathbf{f}: H^2(\mathbb{T}) \times H^2(\mathbb{T}) \to L^2(\mathbb{T}) \times L^2(\mathbb{T})\), necessarily,
\[
\mathbf{L}_0 := \partial_\mathbf{u} \mathbf{f}( \mathbf{u}_0, m_0; \kappa, a, b, d_1, d_2)= \begin{pmatrix}
-m_0 + u_0 + b\kappa^2 m_0 \partial_z^2 & 1 + \eta_0 + a\kappa^2 \partial_z^2\\
1 + a\kappa^2 \partial_z^2 & -m_0 + u_0 + b\kappa^2 m_0 \partial_z^2
\end{pmatrix}
\]
is not an isomorphism. Note that
\begin{equation}\label{2.10}
\mathbf{L}_0 \mathbf{u}_1 e^{\pm inz} =
\begin{pmatrix}
-m_0 + u_0 - b\kappa^2 m_0 n^2 & 1 + \eta_0 - a\kappa^2 n^2\\
1 - a\kappa^2 n^2 & -m_0 + u_0 - b\kappa^2 m_0 n^2
\end{pmatrix}
\mathbf{u}_1 e^{\pm inz} = 0, \quad  n \in \mathbb{Z},
\end{equation}
for some nonzero \( \mathbf{u}_1 \) if and only if
\begin{equation}\label{m_0}
(-m_0 + u_0 -b\kappa^2 m_0 n^2)^2 = (1 + \eta_0 - a \kappa^2 n^2)(1 - a\kappa^2 n^2).
\end{equation}
For \( d_1 = d_2 = 0 \), it simplifies to \(m_0^2(1 + b\kappa^2 n^2)^2 = (1 - a\kappa^2 n^2)^2\), that is,  \( m_0 = \pm \frac{1 - a \kappa^2 n^2}{1 + b \kappa^2 n^2} \); the $\pm$ sign indicates right and left propagating waves. Without loss of generality, we restrict the attention to \( n = 1 \) and we take the + sign. For \( |d_1| \) and \( |d_2| \) sufficiently small, we then use \eqref{2.9}, \eqref{m_0} and make an explicit calculation to find
\begin{subequations}\label{eq:initial_conditions}
\begin{align}
\eta_0(\kappa, a, b, d_1, d_2) =& d_1 \frac{1 - a \kappa^2}{1 + b \kappa^2} + d_2 + O((d_1 + d_2)^2),
\label{eq:eta0}\\
u_0(\kappa, a, b, d_1, d_2) =& d_1 + d_2 \frac{1 - a \kappa^2}{1 + b \kappa^2} + O((d_1 + d_2)^2),
\label{eq:u0}\\
\intertext{and}
m_0(\kappa, a, b, d_1, d_2) =& \frac{1 - a \kappa^2}{1 + b \kappa^2} + \alpha d_1 + \beta d_2 + O((d_1 + d_2)^2),
\label{eq:m0}\\
\intertext{where}
\alpha = \frac{3 + 2b\kappa^2 - a\kappa^2}{2(1 + b\kappa^2)^2}& \quad \text{and} \quad \beta = \frac{3 + b\kappa^2 - 2a\kappa^2}{2(1 + b\kappa^2)^2}.
\label{eq:alpha_beta}
\end{align}
\end{subequations}
A straightforward calculation shows that for any \( \kappa > 0, d_1, d_2 \in \mr \) and \( |d_1|, |d_2| \) sufficiently small, the kernel of \( \mathbf{L}_0 = \partial_\mathbf{u} \mathbf{f}( \mathbf{u}_0, m_0; \kappa, a, b, d_1, d_2) \) in \( L^2 ( \mathbb{T}) \times L^2(\mathbb{T}) \) is two-dimensional and spanned by \( \mathbf{u_1} e^{\pm i z} \) for some nonzero \( \mathbf{u_1} \) satisfying \eqref{2.10}. From \eqref{eq:initial_conditions}, we have
\begin{equation}\label{2.13}
\mathbf{u_1} =
\begin{pmatrix}
1 + \eta_0 - a \kappa^2\\
m_0 - u_0 + b \kappa^2 m_0
\end{pmatrix}
=
\begin{pmatrix}
1 - a \kappa^2 + d_1 \frac{1 - a \kappa^2}{1 + b \kappa^2} + d_2 \\
1 - a \kappa^2 + d_1 \frac{1 - a \kappa^2}{2(1 + b \kappa^2)} + \frac{1}{2}d_2
\end{pmatrix}
+ O((d_1 + d_2)^2).
\end{equation}
Furthermore, \( \mathbf{L}_0 \) is a Fredholm operator of index zero. Using a Lyapunov--Schmidt argument, one can thus establish the existence of a one-parameter family of non-constant, even and smooth solutions of \eqref{2.2} near \( \mathbf{u} = \mathbf{u}_0(\kappa, a, b, d_1, d_2) \) and \( m = m_0(\kappa, a, b, d_1, d_2) \). This argument is elementary and follows the same lines as those in \cite{Hur2, Hur4}, and is accordingly omitted here. The result of this analysis is summarized as following, and the detailed computations are given in Appendix \ref{app A}.
\begin{lemma}\label{le2.1} Assume $a<0<b$ and $a+b\neq0$.  For each \(\kappa > 0, d_1, d_2 \in \mr\) and \(|d_1|, |d_2|\)  sufficiently small, there exists a family of small amplitude $2\pi/\kappa$-periodic traveling waves of \eqref{2.3}
%Throughout the subsection, \( \kappa > 0\) is fixed and suppressed for simplicity of notation; \(d_1, d_2 \in \mr \) and \(|d_1|, |d_2|\) sufficiently small are fixed. There exists a family of small amplitude $2\pi/k$-periodic traveling waves of \eqref{2.3}
\begin{equation}\label{2.14}
\eta(z; \kappa, \varepsilon, d_1, d_2) := \eta\bigl(\kappa(x - m(\kappa, \varepsilon, d_1, d_2)t)\bigr),\quad
u(z; \kappa, \varepsilon, d_1, d_2) := u\bigl(\kappa(x - m(\kappa, \varepsilon, d_1, d_2)t)\bigr)
\end{equation}
for \(|\varepsilon|\) sufficiently small; \( \eta, u \) and \( m \) depend analytically on \( \kappa \) and \( \varepsilon \), \( \eta, u \) are smooth, even and \( 2\pi \)-periodic in \( z \), and \( m \) is even in \( \varepsilon \). Furthermore, as \( \varepsilon \to 0 \),
\begin{subequations}\label{eq:whole_system}
\begin{align}
\eta(z; \kappa, \varepsilon, d_1, d_2) &= \eta_0(\kappa, d_1, d_2) + \varepsilon(1 + \eta_0(\kappa, d_1, d_2) - a\kappa^2) \cos z
+ \varepsilon^2 (A_0 + A_2 \cos 2z) \notag \\
&\quad + O\left(\varepsilon \left(\varepsilon+d_1 + d_2\right)^2\right),
\label{eq:eta_expansion}\\
u(z; \kappa, \varepsilon, d_1, d_2) &= u_0(\kappa, d_1, d_2) + \varepsilon \left(m_0 (\kappa, d_1, d_2) - u_0 (\kappa, d_1, d_2) + b \kappa^2 m_0 (\kappa, d_1, d_2)\right) \cos z \notag \\
&\quad + \varepsilon^2 (B_0 + B_2 \cos 2z) + O\left(\varepsilon \left(\varepsilon+d_1 + d_2\right)^2\right),
\label{eq:u_expansion}\\
\intertext{and}
m(\kappa, \varepsilon, d_1, d_2) &= m_0(\kappa, d_1, d_2) + \varepsilon^2 m_2 + O\left(\varepsilon \left(\varepsilon+d_1 + d_2\right)^2\right),
\label{eq:v_expansion}
\end{align}
\end{subequations}
with
\begin{subequations}\label{eq:coefficients}
\begin{align}
A_0 &= -\frac{(1 + b\kappa^2) \left(3 + (-2a + b)\kappa^2 \right) m_0^2}{4(1 - m_0^2)},
\label{eq:A0}\\
A_2 &= \frac{3 (1 + b\kappa^2) \left(1 - 4ab\kappa^4 + (-2a + 3b)\kappa^2\right) m_0^2}{4\left(-(1 - 4a\kappa^2)^2 + (1 + 4b\kappa^2)^2 m_0^2\right)},
\label{eq:A2}\\
B_0 &= -\frac{(1 + b\kappa^2) m_0 \left(2(1 - a\kappa^2) + (1 + b\kappa^2) m_0^2\right)}{4(1 - m_0^2)},
\label{eq:B0}\\
B_2 &= \frac{(1 + b\kappa^2) m_0 \left(2 + (-10a + 5b m_0^2) \kappa^2 + m_0^2 + 4\kappa^4 \left(2a^2 + b^2 m_0^2\right)\right)}{4\left(-(1 - 4a\kappa^2)^2 + (1 + 4b\kappa^2)^2 m_0^2\right)},
\label{eq:B2}\\
m_2 &= \frac{2 B_0 + B_2}{2(1 + b\kappa^2)} +  \frac{m_0 (2A_0 + A_2)}{4 (1 - a\kappa^2)}
\label{eq:m2},
\end{align}
\end{subequations}
and \(\eta_0, u_0, m_0\) given in \eqref{eq:initial_conditions}.
\end{lemma}
\begin{remark}
The existence and approximate expressions of small-amplitude periodic traveling wave solutions for $a\neq c$ can be established in an analogous manner. In the interest of the subsequent discussion, however, only the results for $a=c$ are reported here.
\end{remark}
To further simplify the analysis, we take the constant \( d_1 = d_2 = 0 \), and consider the constant solution \( \mathbf{u}_0 = \mathbf{0} \) with \( m_0 = \frac{1 - a\kappa^2}{1 + b\kappa^2} \). Under the assumptions $a<0<b$ and $a+b\neq0$, we have
$b^2m_0^2-a^2=\frac{(a+b)(b-a-2ab\kappa^2)}{(1+b\kappa^2)^2}\neq0$. By continuity of the wave speed, the nondegeneracy condition $b^2m^2-a^2\neq0$ for sufficiently small $|\varepsilon|+|d_1|+|d_2|$.
\section{Spectral stability and Bloch-wave decomposition}
Throughout this section, let \( \mathbf{u} = \mathbf{u}(z; \varepsilon, \kappa) \) with \( \kappa > 0 \) and \( |\varepsilon| \ll 1 \) be the small-amplitude \( 2\pi \)-periodic traveling wave solution of \eqref{2.3}
%given in \eqref{eq:eta_expansion} and \eqref{eq:u_expansion}
with wave speed \( m = m(\varepsilon, \kappa) \), whose existence follows from Lemma \ref{le2.1}. To linearize the system \eqref{2.3} about this periodic solution, we perturb \(\mathbf{u}\) as follows
%whose speed is denoted by \( m = m(\varepsilon; \kappa) \), the existence of which is guaranteed by Lemma 2.1. To linearize the system \eqref{2.3} about this periodic solution, we introduce a perturbation
%\[
%\mathbf{w}(t, z) := \begin{pmatrix}
%\zeta (t, z) \\ \psi (t, z)
%\end{pmatrix}
%\]
%to \(\mathbf{u}\). Hence, \(\mathbf{u}\) can be expressed in the following perturbed form
%Throughout this section, let \( \mathbf{u} = \mathbf{u}(z; \varepsilon, \kappa) \) with \( \kappa > 0 \) and \( |\varepsilon| \ll 1 \) be a small amplitude \( 2\pi \)-periodic traveling wave solution of \eqref{2.3} with wave speed \( m = m(\varepsilon; \kappa) \), the existence of which is guaranteed by Lemma 2.1.

%Linearizing the system \eqref{2.3} about its one-dimensional periodic traveling wave solution \( \mathbf{u} \) given in \eqref{eq:eta_expansion} and \eqref{eq:u_expansion}. Considering a perturbation
%to \(\mathbf{u}\), we assume it satisfies the following form
\[
\mathbf{u} + \varepsilon \mathbf{w}(t, z) =
\begin{pmatrix}
\eta(\kappa(x-mt)) + \varepsilon \zeta(t, \kappa(x-mt)) \\ u(\kappa(x-mt)) + \varepsilon \psi(t, \kappa(x-mt))
\end{pmatrix}.
\]
 When neglecting the higher-order terms \( O(\zeta^2), O(\zeta \psi), O(\psi^2) \), we obtain the equations
\[
(1 - b \kappa^2 \partial_z^2)
\begin{pmatrix}
\zeta \\
\psi
\end{pmatrix}_t = -\kappa \partial_z
\begin{pmatrix}
0 & 1 \\
1 & 0
\end{pmatrix}
\begin{pmatrix}
1 + a \kappa^2 \partial_z^2 & - m + u + b \kappa^2 m \partial_z^2 \\
- m + u + b \kappa^2 m \partial_z^2 & 1 + \eta + a \kappa^2 \partial_z^2
\end{pmatrix}
\begin{pmatrix}
\zeta \\
\psi
\end{pmatrix}.
\]
For \( \mathbf{w}(t, z) = e^{\lambda \kappa t} \mathbf{v}(z) \), \(\lambda \in \mathbb{C} \), we have
\begin{equation}\label{3.1}
\lambda \mathbf{v} = -\partial_z(1 - b\kappa^2 \partial_z^2)^{-1} \begin{pmatrix}
0 & 1 \\
1 & 0
\end{pmatrix} \begin{pmatrix}
1 + a\kappa^2 \partial_z^2 & - m + u + b \kappa^2 m \partial_z^2 \\
- m + u + b \kappa^2 m \partial_z^2 & 1 + \eta + a\kappa^2 \partial_z^2
\end{pmatrix} \mathbf{v} := \mathcal{T}(\varepsilon, \kappa)\mathbf{v},
\end{equation}
where the presence of \( \varepsilon \) in the operator \eqref{3.1} reflects the dependence of $\mathbf{u}$ and $m$ on the expansion parameter \( \varepsilon \) of Lemma \ref{le2.1}.
\begin{definition}[Spectral stability and instability]\label{def3.1}
For a $2 \pi/\kappa$-periodic traveling wave solution $\mathbf{u}(x,t)$ of \eqref{2.1} given in \eqref{eq:whole_system}, we say that \( \mathbf{u} \) is \textit{spectrally unstable} to square integrable perturbations if the \( L^2(\mathbb{R}) \times L^2(\mathbb{R}) \) spectrum of \(\mathcal{T}(\varepsilon, \kappa)\) intersects the open right-half plane of \(\mathbb{C}\), and it is spectrally stable otherwise.
\end{definition}
Due to the fact that \( \mathbf{u} \) is an even function, the spectrum of \( \mathcal{T}(\varepsilon, \kappa) \) is symmetric with respect to both the real and imaginary axes. Then \( \mathbf{u} \) is spectrally unstable if and only if the spectrum of \( \mathcal{T}(\varepsilon, \kappa) \) is not contained in the imaginary axis.

Moreover, as the coefficients of \(\mathcal{T}(\varepsilon, \kappa)\) are periodic functions, according to Floquet theory, all solutions of \eqref{3.1} in \(L^2(\mathbb{R}) \times L^2(\mathbb{R})\) take the form \( \mathbf{v} = e^{i\xi z} \boldsymbol{\phi}(z) \), where \(\xi \in \left(-\frac{1}{2}, \frac{1}{2}\right]\) is the Floquet exponent, and \( \boldsymbol{\phi} \) is a \( 2\pi \)-periodic vector-valued function; see \cite{Haragus} for a similar situation. In this way, the spectral study of the operator \(\mathcal{T}(\varepsilon, \kappa)\) in \(L^2(\mathbb{R}) \times L^2(\mathbb{R})\) is converted into the spectral study of a family of Bloch operators in \(L^2(\mathbb{T}) \times L^2(\mathbb{T})\) parameterized by the Floquet exponent $\xi$. The following lemma gives this exact reformulation.
%Since the coefficients of \( \mathcal{T}(\varepsilon, \kappa) \) are periodic functions, using Floquet theory, all solutions of \eqref{3.1} in \( H^2(\mathbb{T}) \times H^2(\mathbb{T}) \) are of the form \( \mathbf{v} = e^{i\xi z} \boldsymbol{\phi}(z) \) where \( \xi \in \left( -\frac{1}{2}, \frac{1}{2} \right]\) is the Floquet exponent and \( \boldsymbol{\phi} \) is a \( 2\pi \)-periodic vector-valued  function ( in \( H^2(\mathbb{T}) \times H^2(\mathbb{T}) \)); see [36] for a similar situation. This replaces the study of spectrum of the operator \( \mathcal{T}(\varepsilon, \kappa) \) in \( H^2(\mathbb{T}) \times H^2(\mathbb{T}) \) by the study of spectrum of a family of Bloch operators in \( H^2(\mathbb{T}) \times H^2(\mathbb{T}) \) parameterized by the Floquet exponent \( \xi \). We present the precise reformulation in the following lemma.
\begin{lemma}\label{le3.1}
Consider the operator \( \mathcal{T}(\varepsilon, \kappa) \) in \eqref{3.1} acting in \( L^2(\mathbb{R}) \times L^2(\mathbb{R}) \), and the Bloch operators
\begin{equation}\label{3.2}
\begin{aligned}
\mathcal{T}_\xi(\varepsilon, \kappa) =
-(\partial_z + i \xi)&(1 - b \kappa^2 (\partial_z + i \xi)^2)^{-1}\\
&\begin{pmatrix}
- m + u + b \kappa^2 m (\partial_z + i \xi)^2 & 1 + \eta + a \kappa^2 (\partial_z + i \xi)^2 \\
1 + a \kappa^2 (\partial_z + i \xi)^2 & - m + u + b \kappa^2 m (\partial_z + i \xi)^2
\end{pmatrix},
\end{aligned}
\end{equation}
acting in \( L^2(\mathbb{T}) \times L^2(\mathbb{T}) \) with domain  \( H^2(\mathbb{T}) \times H^2(\mathbb{T}) \). Then
\[
\sigma(\mathcal{T}(\varepsilon, \kappa)) = \bigcup_{\xi \in \left(-\frac{1}{2}, \frac{1}{2}\right]} \sigma\left(\mathcal{T}_\xi(\varepsilon, \kappa)\right),
\]
here \( \sigma(\mathcal{T}(\varepsilon, \kappa)) \) denotes the spectrum of the operator \( \mathcal{T}(\varepsilon, \kappa) \).
\end{lemma}
We now give the symmetry property of the operator \( \mathcal{T}_\xi(\varepsilon, \kappa) \), which will be used in the subsequent discussion.
\begin{lemma}[Symmetry property]\label{le3.2}
Assume that \( \xi \in (-\frac{1}{2}, \frac{1}{2}] \). Then the spectrum \( \sigma(\mathcal{T}_\xi(\varepsilon, \kappa)) \) is symmetric with respect to the imaginary axis, and
\(\sigma(\mathcal{T}_\xi(\varepsilon, \kappa)) = \sigma(-\mathcal{T}_{-\xi}(\varepsilon, \kappa)).\)
\end{lemma}
\begin{proof}
We consider \(\Psi(z) = \begin{pmatrix} p(z) \\ q(z) \end{pmatrix}\) and define the operator \(S\) as follows
\[
S \Psi(z) = \overline{\Psi(-z)}.
\]
Denoting \(\tilde{z}:= -z\), we can obtain
\[
\begin{aligned}
\bigl(\mathcal{T}_\xi &(\varepsilon,\kappa)S\Psi\bigr)(z)\\
%&= -\bigl(\partial_z+i\xi\bigr)\bigl(1-b\kappa^2(\partial_z+i\xi)^2\bigr)^{-1}
%\begin{pmatrix}
%-m+u+b\kappa^2m(\partial_z+i\xi)^2 & 1+\eta+a\kappa^2(\partial_z+i\xi)^2 \\
%1+a\kappa^2(\partial_z+i\xi)^2 & -m+u+b\kappa^2m(\partial_z+i\xi)^2
%\end{pmatrix}
%\begin{pmatrix} \overline{p(-z)} \\ \overline{q(-z)}\end{pmatrix} \\
&= -\overline{\left(\frac{\partial_z-i\xi}
{1-b\kappa^2(\partial_z-i\xi)^2}\right)}
\begin{pmatrix}
\overline{\bigl(-m+u+b\kappa^2m(\partial_z-i\xi)^2\bigr) p}+
\overline{\bigl(1+\eta+a\kappa^2(\partial_z-i\xi)^2\bigr) q} \\
\overline{\bigl(1+a\kappa^2(\partial_z-i\xi)^2\bigr) p}+ \overline{\bigl(-m+u+b\kappa^2m(\partial_z-i\xi)^2\bigr) q}
\end{pmatrix}
(-z) \\
&= \overline{\left(\frac{\partial_{\tilde z}+i\xi}{1-b\kappa^2(\partial_{\tilde z}+i\xi)^2}\right)}
\begin{pmatrix}
\overline{\bigl(-m+u+b\kappa^2m(\partial_{\tilde z}+i\xi)^2\bigr) p} +
\overline{\bigl(1+\eta+a\kappa^2(\partial_{\tilde z}+i\xi)^2\bigr) q} \\
\overline{\bigl(1+a\kappa^2(\partial_{\tilde z}+i\xi)^2\bigr) p} +
\overline{\bigl(-m+u+b\kappa^2m(\partial_{\tilde z}+i\xi)^2\bigr) q}
\end{pmatrix}
(\tilde z) \\
&= S\left(\frac{\partial_z+i\xi}{1-b\kappa^2(\partial_z+i\xi)^2}\right)
\begin{pmatrix}
\bigl(-m+u+b\kappa^2m(\partial_z+i\xi)^2\bigr)p+ \bigl(1+\eta+a\kappa^2(\partial_z+i\xi)^2\bigr)q \\
\bigl(1+a\kappa^2(\partial_z+i\xi)^2\bigr)p+ \bigl(-m+u+b\kappa^2m(\partial_z+i\xi)^2\bigr)q
\end{pmatrix}
(z) \\
&= -\bigl(S\mathcal{T}_\xi(\varepsilon,\kappa)\Psi\bigr)(z),
\end{aligned}
\]
%then
%and notice that \(\mathcal{L}_\xi(\varepsilon, \kappa)\) anti-commutes with \(S\),
%\[
%(\mathcal{T}_\xi(\varepsilon, \kappa) \mathcal{S} \Psi)(z) = \mathcal{T}_\xi(\varepsilon, \kappa) \left( \overline{\Psi(-z)} \right) = -(\overline{\mathcal{L}_\xi(\varepsilon, \kappa) \Psi})(-z) = -(\mathcal{S} \mathcal{T}_\xi(\varepsilon, \kappa) \Psi)(z),
%\]
where we have used the fact that \( \mathbf{u} \) is an even function. Assume \( \mu \) is an eigenvalue of \( \mathcal{T}_\xi(\varepsilon, \kappa) \) with associated eigenvector \( \varphi \); this is,
\[
\mathcal{T}_\xi(\varepsilon, \kappa)\varphi = \mu\varphi.
\]
Then we obtain
\[
\mathcal{T}_\xi(\varepsilon, \kappa)S\varphi = -S\mathcal{T}_\xi(\varepsilon, \kappa)\varphi = -\overline{\mu}S\varphi.
\]
Consequently, \(-\overline{\mu}\) is an eigenvalue of \( \mathcal{T}_\xi(\varepsilon, \kappa) \). This implies that the spectrum of \( \mathcal{T}_\xi(\varepsilon, \kappa) \) is symmetric with respect to the imaginary axis.

Let \(\mathcal{R}\) be the reflection operator defined by
\[
\mathcal{R} \Psi(z) = \Psi(-z).
\]
A direct calculation shows that
\[
\begin{aligned}
\bigl(\mathcal{T}_\xi &(\varepsilon,\kappa) \mathcal{R} \Psi\bigr)(z)\\
%&= -\bigl(\partial_z+i\xi\bigr)\bigl(1-b\kappa^2(\partial_z+i\xi)^2\bigr)^{-1}
%\begin{pmatrix}
%-m+u+b\kappa^2m(\partial_z+i\xi)^2 & 1+\eta+a\kappa^2(\partial_z+i\xi)^2 \\
%1+a\kappa^2(\partial_z+i\xi)^2 & -m+u+b\kappa^2m(\partial_z+i\xi)^2
%\end{pmatrix}
%\begin{pmatrix} p(-z)\\q(-z)\end{pmatrix} \\
&= - \frac{\partial_z + i\xi}{1 - b \kappa^2 (\partial_z+i\xi)^2}
\begin{pmatrix}
\bigl(-m+u+b\kappa^2m(\partial_z+i\xi)^2\bigr) p+
\bigl(1+\eta+a\kappa^2(\partial_z+i\xi)^2\bigr) q \\
\bigl(1+a\kappa^2(\partial_z+i\xi)^2\bigr) p+ \bigl(-m+u+b\kappa^2m(\partial_z+i\xi)^2\bigr) q
\end{pmatrix}
(-z) \\
&= \frac{\partial_{\tilde z}-i\xi}{1-b\kappa^2(-\partial_{\tilde z}+i\xi)^2}
\begin{pmatrix}
\bigl(-m+u+b\kappa^2m(-\partial_{\tilde z}+i\xi)^2\bigr) p +
\bigl(1+\eta+a\kappa^2(-\partial_{\tilde z}+i\xi)^2\bigr) q \\
\bigl(1+a\kappa^2(-\partial_{\tilde z}+i\xi)^2\bigr) p +
\bigl(-m+u+b\kappa^2m(-\partial_{\tilde z}+i\xi)^2\bigr) q
\end{pmatrix}
(\tilde z) \\
&= \mathcal{R} \left(\frac{\partial_z-i\xi}{1-b\kappa^2(-\partial_z+i\xi)^2}\right)
\begin{pmatrix}
\bigl(-m+u+b\kappa^2m(-\partial_z+i\xi)^2\bigr)p+
\bigl(1+\eta+a\kappa^2(-\partial_z+i\xi)^2\bigr)q \\
\bigl(1+a\kappa^2(-\partial_z+i\xi)^2\bigr)p+ \bigl(-m+u+b\kappa^2m(-\partial_z+i\xi)^2\bigr)q
\end{pmatrix}
(z) \\
&= -\bigl(\mathcal{R} \mathcal{T}_{-\xi}(\varepsilon,\kappa)\Psi\bigr)(z).
\end{aligned}
\]
%then we have
%\begin{align*}
%(\mathcal{T}_\xi(\varepsilon, \kappa) \mathcal{R} \Psi)(z) &= \mathcal{T}_\xi(\varepsilon, \kappa) (\Psi(-z)) = -(\mathcal{T}_{-\xi}(\varepsilon, \kappa) \Psi)(-z) = -(\mathcal{R} \mathcal{T}_{-\xi}(\varepsilon, \kappa) \Psi)(z).
%\end{align*}
This yields the second property.
\end{proof}
Based on the above lemma, we may assume that \( \xi \in [0, \frac{1}{2}] \) and since \( \kappa > 0 \) is fixed, we denote \( \mathcal{T}(\xi, \varepsilon) = \mathcal{T}_\xi(\varepsilon, \kappa) \) in what follows. %and the quantities \(m_0, \alpha, \beta, m_2, A_0, A_2, B_0, B_2, \gamma \) appearing in the subsequent sections all come from \eqref{eq:initial_conditions}, \eqref{eq:coefficients} and \eqref{eq:gamma}.
\section{Unperturbed operators}\label{sec unper}
For the spectral analysis of the operator \( \mathcal{T}(\xi, \varepsilon) \) in \eqref{3.2}, we rely on perturbation arguments, regarding \( \mathcal{T}(\xi, \varepsilon) \) as a perturbation of the constant coefficient operator \( \mathcal{T}(\xi, 0) \). In fact, it is straightforward to establish the estimate
\begin{equation}\label{4.1}
\left\| \mathcal{T}(\xi, \varepsilon) - \mathcal{T}(\xi, 0) \right\|_{H^2(\mathbb{T}) \times H^2(\mathbb{T}) \to L^2(\mathbb{T}) \times L^2(\mathbb{T})} = O(\varepsilon),
\end{equation}
as \(\varepsilon \to 0\) uniformly for \(\xi \in [0,1/2]\). Therefore, in order to locate the spectrum of \( \mathcal{T}(\xi, \varepsilon) \), we need to determine the spectrum of \( \mathcal{T}(\xi, 0) \). An explicit calculation shows that
%A straightforward Fourier calculation yields that
\begin{equation}\label{4.2}
\mathcal{T}(\xi, 0) \mathbf{e} (n + \xi, \pm) = i\omega(n + \xi, \pm) \mathbf{e} (n + \xi, \pm) \quad \text{for } n \in \mathbb{Z} \text{ and } \xi \in [0, 1/2],
\end{equation}
where
\begin{equation}\label{4.3}
\omega(n + \xi, \pm) = (n + \xi)\left(m_0 \mp \frac{1 - a\kappa^2 (n + \xi)^2}{1 + b\kappa^2 (n + \xi)^2}\right),  \quad \mathbf{e}(n + \xi, \pm)(z) =
\begin{pmatrix}
1 \\
\pm 1
\end{pmatrix} e^{inz}.
\end{equation}
Hence, for any \(\xi \in [0, 1/2]\), the spectrum of \(\mathcal{T}(\xi, 0)\) consists of two families of infinitely many purely imaginary eigenvalues, each of finite multiplicity. In particular, the zero solution of \eqref{2.1} is spectrally stable with respect to square integrable perturbations.

\begin{remark}\label{rem4.1}
It deserves comment here that \(\mathbf{e}(n + \xi, \pm)(z)\) in \eqref{4.3} is a vector-valued function independent of \( \xi \). For \( a \neq c \), a direct calculation yields
\[
\mathbf{e}(n + \xi, \pm)(z) =
\begin{pmatrix}
1\\
\pm \sqrt{\frac{1 - c\kappa^2 (n + \xi)^2}{1 - a\kappa^2 (n + \xi)^2}}
\end{pmatrix} e^{inz},
\]
which does depend on \( \xi \). To avoid complicating the subsequent modulational analysis, we take \( a = c < 0 \), thereby facilitating the employment of a basis for \( \mathcal{T}(\xi, \varepsilon) \).
\end{remark}
For sufficiently small $|\varepsilon|$, Lemma \ref{le3.2} implies that multiple eigenvalues that collide on the imaginary axis may leave it through bifurcation and thus induce instabilities, whereas simple eigenvalues remain purely imaginary for sufficiently small $|\varepsilon|$. Hence, it is now important to determine the locations of these eigenvalues $i\omega(n + \xi, \pm)$ more precisely and, in particular, their multiplicities.

We note that the linear operator \( \mathcal{T}(\xi, 0) \) in \eqref{4.2} takes the form
\begin{equation}\label{mathcalT}
\mathcal{T}(\xi, 0) = J(\xi) L(\xi,0),
\end{equation}
with
\[
 J(\xi) := -(\partial_z +i\xi)\left(1 - b\kappa^2(\partial_z +i\xi)^2\right)^{-1} \begin{pmatrix}
0 & 1 \\
1 & 0
\end{pmatrix}
\]
and
\[
 L(\xi,0) :=
\begin{pmatrix}
1 + a\kappa^2 (\partial_z +i\xi)^2 & -m_0 + b\kappa^2 m_0 (\partial_z +i\xi)^2 \\
-m_0 + b\kappa^2 m_0 (\partial_z +i\xi)^2 & 1 + a\kappa^2 (\partial_z +i\xi)^2
\end{pmatrix}.
\]
The operator \( J(\xi) \) is skew-adjoint, whereas the operator \( L(\xi,0) \) is self-adjoint. Hence, $\mathcal{T}(\xi, 0)$ is a Hamiltonian operator. We use the Krein signature from standard linear Hamiltonian theory to detect possible collisions. Specifically, the Krein signature $K_n^\pm$ of the eigenvalues $i\omega(n + \xi, \pm)$ of $\mathcal{T}(\xi, 0)$ is defined as
\begin{align}\label{eq:Kn}
K_n^\pm :&= \operatorname{sgn} \left( \left\langle L(\xi,0) \begin{pmatrix} 1 \\ \pm 1 \end{pmatrix} e^{inz},
\begin{pmatrix} 1 \\ \pm 1 \end{pmatrix} e^{inz} \right\rangle \right) \notag \\
&= \operatorname{sgn} \left( 2\bigl( (1 - a\kappa^2 (n + \xi)^2) \mp m_0 (1 + b\kappa^2 (n + \xi)^2) \bigr) \right).
\end{align}
A necessary condition for a pair of eigenvalues to leave the imaginary axis after a collision is that they have opposite Krein signatures. We now summarize possible collisions of the eigenvalues \( i\omega(n + \xi, \pm) \) in the following lemma.
\begin{lemma}\label{le4.1}
\begin{enumerate}[label=(\arabic*), leftmargin=*]
\item For the eigenvalue $i\omega(n + \xi, -)$ with $n \in \mathbb{Z}$, we have
\begin{equation}\label{4.4}
K_n^- = \operatorname{sgn} \left( 2\bigl( (1 - a\kappa^2 (n + \xi)^2) + m_0 (1 + b\kappa^2 (n + \xi)^2) \bigr) \right) \equiv 1 > 0.
\end{equation}
Hence, no collision involves the eigenvalue $i\omega(n + \xi, -)$ for any $n \in \mathbb{Z}$.
\item For the eigenvalues $i\omega(n + \xi, +)$, there hold
\begin{enumerate}[label=(\roman*), leftmargin=*]
\item For $\xi = 0$, the collision occurs only at
\[
\omega(0 + 0, +) = \omega(-1 + 0, +) = \omega(1 + 0, +) = 0.
\]
\item There exists some \(\xi_0 \in (0, \tfrac{1}{2}]\) such that collisions may occur between \(i\omega(-1 + \xi_0, +)\) and \(i\omega(n + \xi_0, +)\) for \(n \geq 1\), as well as between \(i\omega(0 + \xi_0, +)\) and \(i\omega(-n + \xi_0, +)\) for \(n \geq 2\).
Moreover, if \(\xi_0 \in \bigl(0, 1 - \tfrac{\sqrt{3}}{3}\bigr]\), then \(i\omega(-1 + \xi_0, +)\) can only possibly collide with \(i\omega(1 + \xi_0, +)\).
\item For $\xi \in (0, \tfrac{1}{2}]$, the following holds
\begin{itemize}
\item For $0 < b\kappa^2 \leq 3$,
\begin{align*}
\cdots &< \omega(-3 + \xi, +) < \omega(-2 + \xi, +) < \omega(0 + \xi, +) < 0 \notag \\
&\quad < \omega(-1 + \xi, +) < \omega(1 + \xi, +) < \omega(2 + \xi, +) < \omega(3 + \xi, +) < \cdots;
\end{align*}
\item For $3 < b\kappa^2 \leq 4$, we have \( \omega(-1 + \xi_0, +) = \omega(1 + \xi_0, +) \;\text{with} \;\xi_0 = \sqrt{1 - \frac{3}{b\kappa^2}}\);
\item For $b\kappa^2 > 4$, we have \( \omega(-2 + \xi_0, +) = \omega(0 + \xi_0, +) \; \text{with} \; \xi_0 = 1 - \sqrt{1 - \frac{3}{b\kappa^2}}\);
\end{itemize}
\end{enumerate}
\item It holds that $\omega(0 + 0, +) = \omega(0 + 0, -) = \omega(-1 + 0, +) = \omega(1 + 0, +) = 0$.
\end{enumerate}
\end{lemma}
\begin{proof}
The results in cases (1) and (3) are obvious and we focus our attention on the proof of case (2). Here we only give the proof for the case $a+b>0$ and the case $a+b<0$ can be treated similarly. At \(\xi = 0\), we find that
\[
\begin{aligned}
\cdots &< \omega(-3 + 0, +) < \omega(-2 + 0, +) < \omega(0 + 0, +) \\
&\quad= \omega(-1 + 0, +) = \omega(1 + 0, +) = 0 < \omega(2 + 0, +) < \omega(3 + 0, +) < \cdots.
\end{aligned}
\]
For \(\xi \in (0, \tfrac{1}{2}]\), it is obvious
\begin{itemize}
\item \(\omega(-1 + \xi, +) = \frac{(a + b)\kappa^2}{1 + b\kappa^2} \frac{(-1 + \xi)((-1 + \xi)^2 -1)}{1 + b\kappa^2(-1 + \xi)^2} > 0\) and \(\omega(0 + \xi, +) = \frac{(a + b)\kappa^2}{1 + b\kappa^2} \frac{\xi(\xi^2 -1)}{1 + b\kappa^2 \xi^2} < 0\).
\item \(\omega(-n + \xi, +) < 0,\ n \geq 2\) and \(\omega(n + \xi, +) > 0,\ n \geq 1\).
\end{itemize}
Consequently, two distinct types of eigenvalue collisions may occur: of \(i\omega(0 + \xi, +)\) and \(i\omega(-n + \xi, +),\ n \geq 2\), and of \(\omega(-1 + \xi, +)\) and \(\omega(n + \xi, +) > 0,\ n \geq 1\). On the other hand, the monotonic characteristic of the function
\(
f(x) = \frac{x(x^2 - 1)}{1+b\kappa^2x^2}
\)
for \(x^2 > \frac{1}{3}\) permits
\[
\cdots < \omega(-3 + \xi, +) < \omega(-2 + \xi, +) < 0 < \omega(1 + \xi, +) < \omega(2 + \xi, +) < \omega(3 + \xi, +) < \cdots .
\]
Additionally, rigorous calculation establishes that when \((\xi - 1)^2 \in [\tfrac{1}{3}, 1)\)
\[
\begin{aligned}
0 &< \omega(-1 + \xi, +) \leq \frac{(a + b)\kappa^2}{1 + b\kappa^2}  \cdot \frac{2\sqrt{3}}{9+3b\kappa^2} < \frac{(a + b)\kappa^2}{1 + b\kappa^2} \cdot \frac{6}{1+4b\kappa^2}\\
&\quad< \omega(2 + \xi, +) = \frac{(a + b)\kappa^2}{1 + b\kappa^2} \frac{(\xi+2)\bigl((\xi+2)^2 - 1\bigr)}{1+b\kappa^2(\xi+2)^2}.
\end{aligned}
\]
Thus \(i\omega(-1 + \xi, +)\) collides possibly only with \(i\omega(1 + \xi, +)\) if \(\xi_0 \in \bigl(0, 1 - \frac{\sqrt{3}}{3}\bigr]\). Besides, if \(b\kappa^2 \leq 3\), then for \(\xi \in (0, \tfrac{1}{2}]\)
\[
\omega(-2 + \xi, +) - \omega(0 + \xi, +) = -\frac{2(a + b)\kappa^2 }{1 + b\kappa^2} \cdot \frac{(\xi - 1)^2 \bigl( b\kappa^2\xi^2 - 2b\kappa^2\xi + 3 \bigr)}{\bigl( b\kappa^2(\xi-2)^2 + 1 \bigr) \bigl( b\kappa^2\xi^2 + 1 \bigr)} < 0,
\]
and
\[
\omega(-1+\xi, +) - \omega(1+\xi, +) = -\frac{2(a + b)\kappa^2 }{1 + b\kappa^2} \cdot \frac{\xi^2 (b\kappa^2 \xi^2 - b\kappa^2 + 3)}{\left(1 + b\kappa^2(b\kappa^2 - 1)^2\right)\left(1 + b\kappa^2(\xi + 1)^2\right)} < 0,
\]
which, when combined with the foregoing arguments, gives the conclusions (iii).
\end{proof}
\begin{remark}\label{rem4.2}
There may exist multiple collisions for \( i\omega(n_1 + \xi, +) = i\omega(n_2 + \xi, -) \) with \( n_1, n_2 \in \mathbb{Z} \setminus \{0\} \), leading to relatively complex situations. These cases will not be considered in the present paper.
\end{remark}

%any of these collisions may lead to unstable eigenvalues of the operator \( \mathcal{T}(\xi, \varepsilon) \). Here, we focus analytically on the relatively manageable case of modulational stability or instability. Specifically, we consider small values of \( \xi > 0 \) for \( i\omega(n + \xi, \pm) \) near the origin in \( \mathbb{C} \). In particular, for \( 0 < b\kappa^2 < 3 \), the only possible source of spectral instability are \( \omega(0 + 0, +) = \omega(0 + 0, -) = \omega(-1 + 0, +) = \omega(1 + 0, +) = 0 \). If modulational instability can be ruled out for \( \xi \ll 1 \), then the corresponding wave is necessarily spectrally stable. For arbitrary \( \xi \) and \( \kappa \), one may generally study \eqref{3.2} numerically.
From the above discussion, it is known that any of these collisions might lead to the appearance of unstable eigenvalues for the operator \( \mathcal{T}(\xi, \varepsilon) \). Here, we analytically focus on the relatively tractable case of modulational stability or instability. Specifically, we consider small values of $\xi > 0$ such that $i\omega(n + \xi, \pm)$ is located near the origin in $\mathbb{C}$. In particular, for $0 < b\kappa^2 \leq 3$, modulational instability is the only possible source of spectral instability; thus, excluding it for $\xi \ll 1$ guarantees spectral stability of the corresponding wave.

\section{Modulational instability index}
In this section, we analyze the modulational instability of the background wave $\mathbf{u}$. To begin with, we determine the spectrum of the operator \( \mathcal{T}(\xi, \varepsilon) \) for \( \xi > 0 \) and \( \xi, |\varepsilon| \) sufficiently small. Note that $\mathcal{T}(\xi, \varepsilon)$ can be viewed as a perturbation of $\mathcal{T}(0,0)$, satisfying
\[
\left\| \mathcal{T}(\xi, \varepsilon) - \mathcal{T}(0,0) \right\|_{H^2(\mathbb{T}) \times H^2(\mathbb{T}) \to L^2(\mathbb{T}) \times L^2(\mathbb{T})} = O(|\varepsilon| + \xi)
\]
uniformly in operator norm as \( |\varepsilon|, \xi \to 0 \). A standard perturbation argument ensures that the spectra of \( \mathcal{T}(\xi, \varepsilon) \) and \( \mathcal{T}(0,0) \) remain close for \( |\varepsilon| \) and \( \xi \) sufficiently small, which together with the result in Lemma \ref{le4.1} provide us with a spectral splitting
\[
\sigma(\mathcal{T}(\xi, \varepsilon)) = \sigma_1(\mathcal{T}(\xi, \varepsilon)) \bigcup \sigma_2(\mathcal{T}(\xi, \varepsilon)), \quad \sigma_1(\mathcal{T}(\xi, \varepsilon)) \bigcap \sigma_2(\mathcal{T}(\xi, \varepsilon)) = \emptyset.
\]
For sufficiently small $|\varepsilon|$, the set $\sigma_1(\mathcal{T}(\xi, \varepsilon))$ consists of four eigenvalues that arise from perturbing the eigenvalues $i\omega(\xi, \pm)$ and $i\omega(\pm 1 + \xi, +)$ of $\mathcal{T}(\xi, 0)$, all of which lie near the origin in $\mathbb{C}$. Whereas $\sigma_2(\mathcal{T}(\xi, \varepsilon))$ corresponds to the spectral continuation of all eigenvalues $i\omega(n + \xi, \pm), |n| \geqslant 2$. We now state the main result of this section.
%In contrast, $\sigma_2(\mathcal{T}(\xi, \varepsilon))$ originates from the eigenvalues $i\omega(n + \xi, \pm)$ with $|n| \geq 2$. For sufficiently small $\xi$ and $|\varepsilon|$, this set is bounded away from the origin. Therefore, we mainly focus on the locations of  the four eigenvalues in $\sigma_1(\mathcal{T}(\xi, \varepsilon))$.
%The set \( \sigma_1(\mathcal{T}(\xi, \varepsilon)) \) consists of the four eigenvalues which are the continuation, for small \( |\varepsilon| \), of the eigenvalues \( i\omega(\xi, \pm), i\omega(\pm 1 + \xi, +) \) of \( \mathcal{T}(\xi,0) \), whereas the set \( \sigma_2(\mathcal{T}(\xi, \varepsilon)) \) is the continuation of the eigenvalues \( i\omega(n + \xi, \pm), |n| \geq 2 \). For \( \xi \) and \( |\varepsilon| \) sufficiently small, \( \sigma_2(\mathcal{T}(\xi, \varepsilon)) \) is a subset of the imaginary axis as \( K_n = \pm 1 \) in \eqref{4.4}. Then we just need to determine the locations of the four eigenvalues in \( \sigma_1(\mathcal{T}(\xi, \varepsilon)) \). Now, we give the main result of the present paper.
\begin{theorem}[Modulational Instability Index for \eqref{2.1}]
For $b^2 m^2 - a^2 \neq 0$ and $a + b \neq 0$, a \( 2\pi/\kappa \)-periodic traveling wave of \eqref{2.1} with sufficiently small amplitude is modulationally unstable if
%A sufficiently small, \( 2\pi/\kappa \)-periodic traveling wave of \eqref{2.1} is modulationally unstable if
\(b\kappa^2 - 3 > 0\), while it is modulationally stable if \(b\kappa^2 - 3 < 0\).
\end{theorem}
%The remainder of this section is devoted to the proof of the above theorem.
\begin{proof}
To locate the four eigenvalues in \( \sigma_1 \left( \mathcal{T}(\xi, \varepsilon) \right) \) that lie near the origin in \( \mathbb{C} \), we construct a suitable basis \( \{\phi_k(z; \xi, \varepsilon)\}_{k=1,2,3,4} \)  for the associated spectral subspace and compute the \( 4 \times 4 \) matrices
%For \( \xi > 0 \), \( \varepsilon \in \mathbb{R} \) and \( \xi, |\varepsilon| \) sufficiently small, the \( L^2(\mathbb{T}) \times L^2(\mathbb{T}) \) spectrum of \( \mathcal{T}(\xi, \varepsilon) \) contains four eigenvalues \( i\omega(\xi, \pm) \), \( i\omega(\pm 1 + \xi, +) \)
%\( \lambda_1(\xi, \varepsilon), \lambda_2(\xi, \varepsilon), \lambda_3(\xi, \varepsilon), \) and \( \lambda_4(\xi, \varepsilon) \)
%in the vicinity of the origin in \( \mathbb{C} \). We will construct a suitable basis \( \{\phi_k(z; \xi, \varepsilon)\}_{k=1,2,3,4} \)  for the associated spectral subspace and compute the \( 4 \times 4 \) matrix
\begin{equation}\label{5.3}
\mathbf{L}(\xi, \varepsilon) = \left( \frac{\langle \mathcal{T}(\xi, \varepsilon)\phi_k, \phi_{\ell} \rangle}{\langle \phi_k, \phi_k \rangle} \right)_{k, \ell=1,2,3,4},
\end{equation}
and
\begin{equation}\label{5.4}
\mathbf{I}(\xi, \varepsilon) = \left( \frac{\langle \phi_k, \phi_{\ell} \rangle}{\langle \phi_k, \phi_k \rangle} \right)_{k, \ell=1,2,3,4}.
\end{equation}
Then, the perturbation theory (see \cite[Section 4.3.5]{ka2013}, for details) shows that for \( \xi \text{ and } |\varepsilon| \) sufficiently small, the roots of \( \det(\mathbf{L} - \lambda\mathbf{I})=0 \) coincide with the eigenvalues of \( \mathcal{T}(\xi, \varepsilon) \) up to terms of order $\xi^2$ and $\varepsilon$.
%eigenvalues of \( \mathcal{T}(\xi, \varepsilon) \) agree in location and multiplicity with the roots of the characteristic equation \( \det(\mathbf{L} - \lambda\mathbf{I})=0 \).

For \(\varepsilon = 0\) and $\xi$ sufficiently small, we adopt the following real basis to facilitate the subsequent analysis
%Note from \eqref{4.3} that \[\omega(0,+) = \omega(0,-) = \omega(1,+) = \omega(-1,+) = 0,\]
%by brutal force, zero is an \( L^2(\mathbb{T}) \times L^2(\mathbb{T}) \) eigenvalue of \( \mathcal{T}(0, 0) \) with multiplicity 4. Note that
\begin{equation}\label{5.5}
\begin{aligned}
\phi_1(z; \xi, 0) &:= \frac{1}{2} (\mathbf{e}(1,+) + \mathbf{e}(-1,-))(z) =\begin{pmatrix}
1 \\
1
\end{pmatrix} \cos z, \\
\phi_2(z; \xi, 0) &:= \frac{1}{2i} (\mathbf{e}(1,+) - \mathbf{e}(-1,-))(z) =\begin{pmatrix}
1 \\
1
\end{pmatrix} \sin z,\\
\phi_3(z; \xi, 0) &:= \frac{1}{2} \left( (\beta - \alpha)(1 + m_0)\mathbf{e}(0,+) + (\alpha + \beta)(m_0 - 1) \mathbf{e}(0,-) \right) = \begin{pmatrix}
\beta m_0 - \alpha\\
\beta - \alpha m_0
\end{pmatrix},\\
\phi_4(z; \xi, 0) &:= \frac{1}{2} \left( (\alpha + \beta)(m_0 - 1)\mathbf{e}(0,+) - (\beta - \alpha)(1 + m_0) \mathbf{e}(0,-) \right) = \begin{pmatrix}
-\beta + \alpha m_0\\
\beta m_0 - \alpha
\end{pmatrix},
\end{aligned}
\end{equation}
where $m_0$, $\alpha$, $\beta$ are given in \eqref{eq:m0} and \eqref{eq:alpha_beta}.

For \( |\varepsilon| \) sufficiently small but \( \xi = 0 \), we claim that the operator \( \mathcal{T}(0, \varepsilon) \) on \( L^2(\mathbb{T}) \times L^2(\mathbb{T}) \) has zero as a generalized eigenvalue, with algebraic multiplicity 4 and geometric multiplicity 3. In fact, differentiating \eqref{2.3} with respect to \( z, \varepsilon, d_1, d_2 \) and evaluating the result at \( d_1 = d_2 = 0 \), we obtain
\[
\mathcal{T}(0, \varepsilon)(\partial_z \mathbf{u}) = 0, \quad
\mathcal{T}(0, \varepsilon)(\partial_\varepsilon \mathbf{u}) = -(\partial_\varepsilon m)(\partial_z \mathbf{u}),
\]
\[
\mathcal{T}(0, \varepsilon)(\partial_{d_1} \mathbf{u}) = -(\partial_{d_1} m)(\partial_z \mathbf{u}), \quad
\mathcal{T}(0, \varepsilon)(\partial_{d_2} \mathbf{u}) = -(\partial_{d_2} m)(\partial_z \mathbf{u}),
\]
respectively. Using the expansions of \( \mathbf{u} \) and \( m \) given in \eqref{eq:whole_system}, we obtain a basis that is compatible with the basis found at \( \varepsilon = 0 \) as follows
\begin{subequations}\label{eq:phi_functions}
\begin{align}
\phi_1(z; 0, \varepsilon) :&= \frac{1}{\alpha(1 - a\kappa^2)} \left( (\partial_\varepsilon \mathbf{u})(\partial_{d_1} m) - (\partial_{d_1} \mathbf{u})(\partial_\varepsilon m) \right)(z) \notag \\
&= \begin{pmatrix} 1 \\ 1 \end{pmatrix} \cos z + 2\varepsilon \begin{pmatrix} \frac{\alpha A_0 - m_2 m_0}{\alpha(1 - a\kappa^2)} \\ \frac{\alpha B_0 - m_2}{\alpha(1 - a\kappa^2)} \end{pmatrix} + 2\varepsilon \begin{pmatrix} \frac{A_2}{1 - a\kappa^2} \\ \frac{B_2}{1 - a\kappa^2} \end{pmatrix} \cos 2z + O(\varepsilon^2),
\label{eq:phi1}\\
\phi_2(z; 0, \varepsilon) :&= - \frac{1}{\varepsilon(1 - a\kappa^2)} \left( \partial_z \mathbf{u} \right)(z) \notag \\
&= \begin{pmatrix} 1 \\ 1 \end{pmatrix} \sin z + 2\varepsilon \begin{pmatrix} \frac{A_2}{1 - a\kappa^2} \\ \frac{B_2}{1 - a\kappa^2} \end{pmatrix} \sin 2z + O(\varepsilon^2),
\label{eq:phi2}\\
\phi_3(z; 0, \varepsilon) :&= \left( (\partial_{d_1} \mathbf{u})(\partial_{d_2} m) - (\partial_{d_2} \mathbf{u})(\partial_{d_1} m) \right)(z) \notag \\
&= \begin{pmatrix} \beta m_0 - \alpha \\ \beta - \alpha m_0 \end{pmatrix} + \varepsilon \begin{pmatrix} \beta m_0 - \alpha \\ \alpha m_0 - \beta \end{pmatrix} \cos z + O(\varepsilon^2),
\label{eq:phi3}\\
\phi_4(z; 0, \varepsilon) :&= \frac{4\alpha \beta m_0 - (\alpha^2 + \beta^2)(m_0^2 + 1)}{\beta (1 - m_0^2)} (\partial_{d_2} \mathbf{u}) + \frac{2\beta m_0 - \alpha(m_0^2 + 1)}{\beta(1 - m_0^2)} \phi_3(z; 0, \varepsilon) \notag \\
&= \begin{pmatrix} \alpha m_0 - \beta \\ \beta m_0 - \alpha \end{pmatrix} + \varepsilon \begin{pmatrix} \alpha m_0 - \beta \\ \alpha - \beta m_0 + \gamma \end{pmatrix} \cos z + O(\varepsilon^2).
\label{eq:phi4}
\end{align}
\end{subequations}
Specifically,
\[
\mathcal{T}(0, \varepsilon) \phi_k = 0 \quad \text{for } k = 1, 2, 3 \quad \text{and} \quad \mathcal{T}(0, \varepsilon) \phi_4 = \varepsilon \frac{4\alpha \beta m_0 - (\alpha^2 + \beta^2)(m_0^2 + 1)}{1 - m_0^2}(1 - a\kappa^2) \phi_2,
\]
where the values \(m_0, \alpha, \beta, m_2, A_0, A_2, B_0, B_2 \) are defined in \eqref{eq:initial_conditions}, \eqref{eq:coefficients}, and
\begin{equation}\label{eq:gamma}
\gamma: = \frac{(1 + b\kappa^2)(\alpha^2 + \beta^2)(1 + m_0^2) - 4(1 + b\kappa^2)\alpha \beta m_0}{-1 + m_0^2}.
\end{equation}
Lemma \ref{le2.1} implies that \( \phi_j(\cdot; 0, \varepsilon), j=1,2,3,4 \), depend analytically on a sufficiently small \( |\varepsilon| \). For \( \varepsilon = 0 \), they reduce to \eqref{5.5}.

To summarize, when \( \varepsilon = 0\) and $\xi$ is sufficiently small, \( \mathcal{T}(\xi,0) \) has four purely imaginary eigenvalues near the origin, and the functions in \eqref{5.5} form an orthogonal basis of the associated spectral subspace. When \( \xi = 0 \) and \( |\varepsilon| \) is sufficiently small, \( \mathcal{T}(0, \varepsilon) \) has four eigenvalues at the origin, and the functions in \eqref{eq:phi_functions} form a basis of the corresponding eigenspace. By spectral perturbation theory, the functions \( \phi_j(\cdot; 0, \varepsilon) \) can be extended into a \( \xi \)-dependent basis of the spectral subspace for \( 0 < |\varepsilon|, \xi \ll 1 \). However, as discussed in \cite{Hur1, Johnson1}, variations in the basis functions \( \phi_j(\cdot; \xi, \varepsilon) \) do not affect the asymptotic calculation below since they only contribute to higher-order terms that are not needed here. Therefore, in what follows, the calculations are performed using the \( \xi \)-independent basis \( \phi_j(\cdot; 0, \varepsilon) \).

For \( |\varepsilon| \) sufficiently small, we expand \( \mathcal{T}(\xi, \varepsilon) \) using the Baker-Campbell-Hausdorff formula as follows
\begin{equation}\label{5.7}
\mathcal{T}(\xi, \varepsilon) = \mathcal{T}_0 + i\xi\mathcal{T}_1 - \frac{1}{2}\xi^2\mathcal{T}_2 + O(\xi^3),
\end{equation}
as \(\xi \to 0 \), where
\begin{align*}
\mathcal{T}_0 &:= \mathcal{T}(0,\varepsilon) = \mathcal{T}(0, 0) + \varepsilon T_0^\varepsilon + O(\varepsilon^2),\\
\mathcal{T}_1 &:= [\mathcal{T}_0, z] = [\mathcal{T}(0, 0), z] + \varepsilon T_1^\varepsilon + O(\varepsilon^2),\\
\mathcal{T}_2 &:= [\mathcal{T}_1, z] = [[\mathcal{T}_0, z], z] + O(\varepsilon).
\end{align*}
Note that \( \mathcal{T}_1 \) and \( \mathcal{T}_2 \) are well defined in the periodic setting even though $z$ is not. From \eqref{3.2} and \eqref{eq:whole_system}, we obtain
\begin{align*}
\mathcal{T}_0=\mathcal{T}(0,\varepsilon) &= -\partial_z(1 - b\kappa^2 \partial_z^2)^{-1}
\begin{pmatrix}
- m_0 + b\kappa^2 m_0 \partial_z^2 & 1 + a\kappa^2 \partial_z^2\\
1 + a\kappa^2 \partial_z^2 & - m_0 + b\kappa^2 m_0 \partial_z^2
\end{pmatrix} \\
&\quad + \varepsilon \left( -\partial_z (1 - b\kappa^2 \partial_z^2)^{-1}(1 - a\kappa^2) \right)
\begin{pmatrix}
1 & 1\\
0 & 1
\end{pmatrix} \cos z + O(\varepsilon^2)\\
&=\mathcal{T}(0, 0) + \varepsilon T_0^\varepsilon+ O(\varepsilon^2).
\end{align*}
Thus,
\begin{align*}
T_1^\varepsilon = [T_0^\varepsilon, z] = - (1 - a\kappa^2)[\partial_z (1 - b\kappa^2 \partial_z^2)^{-1}, z]
\begin{pmatrix}
1 & 1\\
0 & 1
\end{pmatrix} \cos z.
\end{align*}

To facilitate explicit calculation, we rearrange
\begin{align}
\mathcal{T}(\xi, \varepsilon) &= \mathcal{T}(0, 0) + i\xi[\mathcal{T}(0, 0), z] - \frac{1}{2}\xi^2[[\mathcal{T}_0, z], z] + \varepsilon T_0^\varepsilon + i\xi \varepsilon T_1^\varepsilon + O(\xi^3 + \xi^2\varepsilon + \varepsilon^2) \notag\\
&=: T_0^0 + \varepsilon T_0^\varepsilon + i\xi\varepsilon T_1^\varepsilon + O\left( \xi^3 + \xi^2 \varepsilon + \varepsilon^2 \right),
\label{eq:L_expansion}
\end{align}
as \( \xi, \varepsilon \to 0 \), and note that \( T_0^0 \) and \( \mathcal{T}(\xi, 0) \) agree up to terms of order \( \xi^2 \) for \( \xi > 0 \) and sufficiently small. Furthermore, using \eqref{4.2} and its Taylor expansion, we obtain
\begin{align*}
\mathcal{T}(\xi, 0)\begin{pmatrix} 1\\ \pm 1 \end{pmatrix} e^{inz} &= i(n + \xi)\left(m_0 \mp \frac{1 - a\kappa^2 (n + \xi)^2}{1 + b\kappa^2(n + \xi)^2}\right)\begin{pmatrix} 1\\ \pm 1 \end{pmatrix} e^{inz}\\
&=\Bigg(in\left(m_0 \mp \frac{1 - a\kappa^2 n^2}{1 + b\kappa^2 n^2}\right) + i\xi\left(m_0 \mp \frac{1 - (3a + b)\kappa^2 n^2 - ab\kappa^4 n^4}{(1 + b\kappa^2 n^2)^2}\right) \\
&\qquad \pm i\xi^2 \frac{(a + b)\kappa^2 n (3 - b\kappa^2 n^2)}{(1 + b\kappa^2 n^2)^3}\Bigg)\begin{pmatrix} 1\\ \pm 1 \end{pmatrix} e^{inz} + O(\xi^3) \\
&= T_0^0 \begin{pmatrix} 1\\ \pm 1 \end{pmatrix} e^{inz} + O(\xi^3).
\end{align*}
Note that, for any \(v, \varphi \in\mr\) and \( n \in \mathbb{Z} \),
\[
\begin{pmatrix} v \\ \varphi \end{pmatrix} e^{inz} = \frac{v + \varphi}{2}\begin{pmatrix} 1 \\ 1 \end{pmatrix} e^{inz} + \frac{v - \varphi}{2}\begin{pmatrix} 1 \\ -1 \end{pmatrix} e^{inz}.
\]
Then an explicit calculation leads to
\begin{subequations}\label{eq:operations}
\begin{align}
T_0^0 \begin{pmatrix} v \\ \varphi \end{pmatrix} e^{inz}
&= i \Biggl( n\begin{pmatrix} v m_0 - \varphi \frac{1 - a\kappa^2 n^2}{1 + b\kappa^2 n^2} \\ \varphi m_0 - v \frac{1 - a\kappa^2 n^2}{1 + b\kappa^2 n^2} \end{pmatrix} \notag + \xi \begin{pmatrix} v m_0 - \varphi \frac{1 - (3a + b)\kappa^2 n^2 - ab\kappa^4 n^4}{(1 + b\kappa^2 n^2)^2} \\ \varphi m_0 - v \frac{1 - (3a + b)\kappa^2 n^2 - ab\kappa^4 n^4}{(1 + b\kappa^2 n^2)^2} \end{pmatrix} \notag \\
&\quad + \xi^2 \begin{pmatrix} \varphi \\ v \end{pmatrix} \frac{(a + b)\kappa^2 n (3 - b\kappa^2 n^2)}{(1 + b\kappa^2 n^2)^3} \Biggr) e^{inz},
\label{eq:L2_action}\\
T_0^\varepsilon \begin{pmatrix} v \\ \varphi \end{pmatrix} e^{inz}
&= -(1-a\kappa^2) \partial_z \left(1-b\kappa^2\partial_z^2\right)^{-1} \begin{pmatrix} 1 & 1 \\ 0 & 1 \end{pmatrix} \cos z \begin{pmatrix} v \\ \varphi \end{pmatrix} e^{inz} \notag \\
&= -(1-a\kappa^2) \partial_z \left(1-b\kappa^2\partial_z^2\right)^{-1} \begin{pmatrix} v+\varphi \\ \varphi \end{pmatrix} \left( \frac{e^{i(n+1)z}+e^{i(n-1)z}}{2} \right) \notag \\
&= -\frac{i(1-a\kappa^2)(n+1)}{2\left(1+b\kappa^2(n+1)^2\right)} \begin{pmatrix} v+\varphi \\ \varphi \end{pmatrix} e^{i(n+1)z} \notag \\
&\quad -\frac{i(1-a\kappa^2)(n-1)}{2\left(1+b\kappa^2(n-1)^2\right)} \begin{pmatrix} v+\varphi \\ \varphi \end{pmatrix} e^{i(n-1)z},
\label{eq:T0_action}\\
T_1^\varepsilon \begin{pmatrix} v \\ \varphi \end{pmatrix} e^{inz}
&= -(1-a\kappa^2)\left[\partial_z(1-b\kappa^2\partial_z^2)^{-1},\,z\right] \begin{pmatrix} 1 & 1 \\ 0 & 1 \end{pmatrix} \cos z \begin{pmatrix} v \\ \varphi \end{pmatrix} e^{inz} \notag \\
&= -(1-a\kappa^2)\left[\partial_z(1-b\kappa^2\partial_z^2)^{-1},\,z\right] \begin{pmatrix} v+\varphi \\ \varphi \end{pmatrix} \left( \frac{e^{i(n+1)z}+e^{i(n-1)z}}{2} \right) \notag \\
&= -\frac{(1-a\kappa^2)\big(1-b\kappa^2(n+1)^2\big)}{2\big(1+b\kappa^2(n+1)^2\big)^2} \begin{pmatrix} v+\varphi \\ \varphi \end{pmatrix} e^{i(n+1)z} \notag \\
&\quad -\frac{(1-a\kappa^2)\big(1-b\kappa^2(n-1)^2\big)}{2\big(1+b\kappa^2(n-1)^2\big)^2} \begin{pmatrix} v+\varphi \\ \varphi \end{pmatrix} e^{i(n-1)z},
\label{eq:T1_action}
\end{align}
\end{subequations}
where the commutator in \eqref{eq:T1_action} is computed as
\begin{equation}\label{eq:commutator}
[\partial_z (1 - b\kappa^2 \partial_z^2)^{-1}, z] e^{inz} = \frac{1 - b\kappa^2 n^2}{(1 + b\kappa^2 n^2)^2} e^{inz},
\end{equation}
and a detailed derivation of \eqref{eq:commutator} is provided in Appendix \ref{app B}.

Now, to find the action of the operator \( \mathcal{T} (\xi, \varepsilon) \) in \eqref{eq:L_expansion} on the generalized kernel, we use the expansion \( \mathcal{T} (\xi, \varepsilon) e^{i n \xi} \) rather than computing tedious Fourier series expansions, as
\[
\mathcal{T} (\xi, \varepsilon)(\cos nz) = \mathcal{T} (\xi, \varepsilon) \left(\frac{e^{inz} + e^{-inz}}{2}\right) \quad \text{and} \quad \mathcal{T} (\xi, \varepsilon)(\sin nz) = \mathcal{T} (\xi, \varepsilon) \left(\frac{e^{inz} - e^{-inz}}{2i}\right).
\]
We use the above and \eqref{eq:operations} to arrive at
\begin{align*}
T_0^0 \begin{pmatrix}v \\ \varphi\end{pmatrix}\cdot 1 &= i\xi\begin{pmatrix}v m_0-\varphi\\ \varphi m_0-v\end{pmatrix} + O(\xi^3), \\
T_0^0 \begin{pmatrix}v\\ \varphi\end{pmatrix}\begin{Bmatrix}\sin z\\ \cos z\end{Bmatrix}
&= \begin{pmatrix}v m_0-\varphi m_0\\ \varphi m_0-v m_0\end{pmatrix}\begin{pmatrix}\cos z\\ -\sin z\end{pmatrix}
+i\xi\begin{pmatrix}
v m_0-\varphi \dfrac{1-(3a+b)\kappa^2-ab\kappa^4}{(1+b\kappa^2)^2}\\
\varphi m_0-v \dfrac{1-(3a+b)\kappa^2-ab\kappa^4}{(1+b\kappa^2)^2}
\end{pmatrix}\begin{pmatrix}\sin z\\ \cos z\end{pmatrix}\\
&\quad+\xi^2\begin{pmatrix}\varphi\\ v\end{pmatrix}\frac{(a+b)\kappa^2(3-b\kappa^2)}{(1+b\kappa^2)^3}
\begin{pmatrix}\cos z\\ -\sin z\end{pmatrix} + O(\xi^3), \\
T_0^0 \binom{v}{\varphi}\begin{Bmatrix}\sin2z\\\cos2z\end{Bmatrix}
&= 2\begin{pmatrix}
v m_0-\varphi \dfrac{1-4a\kappa^2}{1+4b\kappa^2} \\
\varphi m_0-v \dfrac{1-4a\kappa^2}{1+4b\kappa^2}
\end{pmatrix}\begin{pmatrix}\cos2z\\-\sin2z\end{pmatrix}\\
&\quad + i\xi\begin{pmatrix}
v m_0-\varphi \dfrac{1-4(3a+b)\kappa^2-16ab\kappa^4}{(1+4b\kappa^2)^2} \\
\varphi m_0-v \dfrac{1-4(3a+b)\kappa^2-16ab\kappa^4}{(1+4b\kappa^2)^2}
\end{pmatrix}\begin{pmatrix}\sin2z\\\cos2z\end{pmatrix} \\
&\quad+\xi^2\begin{pmatrix}\varphi\\ v\end{pmatrix}
\frac{2(a+b)\kappa^2(3-4b\kappa^2)}{(1+4b\kappa^2)^3}
\begin{pmatrix}\cos2z\\-\sin2z\end{pmatrix}+ O(\xi^3),\\
T_0^\xi \begin{pmatrix} v \\ \varphi \end{pmatrix} \cdot 1
&= -i \frac{1-a\kappa^2}{2(1+b\kappa^2)} \begin{pmatrix} v+\varphi \\ \varphi \end{pmatrix} e^{iz}
+i \frac{1-a\kappa^2}{2(1+b\kappa^2)} \begin{pmatrix} v+\varphi \\ \varphi \end{pmatrix} e^{-iz} \\
&= \frac{1-a\kappa^2}{1+b\kappa^2} \begin{pmatrix} v+\varphi \\ \varphi \end{pmatrix} \sin z,\\
T_0^\xi \begin{pmatrix} v \\ \varphi \end{pmatrix} \begin{Bmatrix} \sin z \\ \cos z \end{Bmatrix}
&= \frac{1-a\kappa^2}{1+4b\kappa^2} \begin{pmatrix} v+\varphi \\ \varphi \end{pmatrix} \begin{pmatrix} -\cos2z \\ \sin2z \end{pmatrix}, \\
T_1^\xi \begin{pmatrix} v \\ \varphi \end{pmatrix} \cdot 1
&= -\frac{(1-a\kappa^2)(1-b\kappa^2)}{2(1+b\kappa^2)^2} \begin{pmatrix} v+\varphi \\ \varphi \end{pmatrix} e^{iz}
-\frac{(1-a\kappa^2)(1-b\kappa^2)}{2(1+b\kappa^2)^2} \begin{pmatrix} v+\varphi \\ \varphi \end{pmatrix} e^{-iz} \\
&= -\frac{(1-a\kappa^2)(1-b\kappa^2)}{(1+b\kappa^2)^2} \begin{pmatrix} v+\varphi \\ \varphi \end{pmatrix} \cos z, \\
T_1^\xi \begin{pmatrix} v \\ \varphi \end{pmatrix} \begin{pmatrix} \sin z \\ \cos z \end{pmatrix}
&= \begin{pmatrix} 0 \\ -\dfrac{1-a\kappa^2}{2} \begin{pmatrix} v+\varphi \\ \varphi \end{pmatrix} \end{pmatrix}
-\frac{(1-a\kappa^2)(1-4b\kappa^2)}{2(1+4b\kappa^2)^2} \begin{pmatrix} v+\varphi \\ \varphi \end{pmatrix} \begin{pmatrix} \sin2z \\ \cos2z \end{pmatrix}.
\end{align*}

Employing the above results together with \eqref{eq:L_expansion}, a lengthy but explicit calculation shows that
\begin{align*}
\mathcal{T} \phi_1 &= i\xi \frac{2(a + b)\kappa^2}{(1 + b\kappa^2)^2} \begin{pmatrix} 1 \\ 1 \end{pmatrix} \cos z - 4\varepsilon
\begin{pmatrix} \frac{A_2}{1 - a\kappa^2} m_0 - \frac{B_2}{1 - a\kappa^2} \frac{1 - 4a\kappa^2}{1 + 4b\kappa^2} \\ \frac{B_2}{1 - a\kappa^2} m_0 - \frac{A_2}{1 - a\kappa^2} \frac{1 - 4a\kappa^2}{1 + 4b\kappa^2} \end{pmatrix} \sin 2z + \varepsilon \frac{1 - a\kappa^2}{1 + 4b\kappa^2}\begin{pmatrix} 2 \\ 1 \end{pmatrix} \sin 2z \\
&\quad- i\xi \varepsilon \frac{1 - a\kappa^2}{2}\begin{pmatrix} 2 \\ 1 \end{pmatrix} + 2i\xi \varepsilon \begin{pmatrix} \frac{\alpha A_0 - m_2 m_0}{\alpha(1 - a\kappa^2)} m_0 - \frac{\alpha B_0 - m_2}{\alpha(1 - a\kappa^2)} \\ \frac{\alpha B_0 - m_2}{\alpha(1 - a\kappa^2)} m_0 - \frac{\alpha A_0 - m_2 m_0}{\alpha(1 - a\kappa^2)} \end{pmatrix} - i\xi \varepsilon \frac{(1 - a\kappa^2)(1 - 4b\kappa^2)}{2(1 + 4b\kappa^2)^2}\begin{pmatrix} 2 \\ 1 \end{pmatrix} \cos 2z \\
&\quad + 2i\xi \varepsilon\begin{pmatrix} \frac{A_2}{1 - a\kappa^2} m_0 - \frac{B_2}{1 - a\kappa^2} \frac{1 - 4(3a + b)\kappa^2 - 16ab\kappa^4}{(1 + 4b\kappa^2)^2} \\ \frac{B_2}{1 - a\kappa^2} m_0 - \frac{A_2}{1 - a\kappa^2} \frac{1 - 4(3a + b)\kappa^2 - 16ab\kappa^4}{(1 + 4b\kappa^2)^2} \end{pmatrix} \cos 2z - \xi^2 \frac{(a + b)\kappa^2(3 - b\kappa^2)}{(1 + b\kappa^2)^3}\begin{pmatrix} 1 \\ 1 \end{pmatrix} \sin z\\
&\quad + O\left( \xi^3 + \xi^2 \varepsilon + \varepsilon^2 \right), \\
\mathcal{T} \phi_2 &= i\xi \frac{2(a + b)\kappa^2}{(1 + b\kappa^2)^2} \begin{pmatrix} 1 \\ 1 \end{pmatrix} \sin z + 4\varepsilon
\begin{pmatrix} \frac{A_2}{1 - a\kappa^2} m_0 - \frac{B_2}{1 - a\kappa^2} \frac{1 - 4a\kappa^2}{1 + 4b\kappa^2} \\ \frac{B_2}{1 - a\kappa^2} m_0 - \frac{A_2}{1 - a\kappa^2} \frac{1 - 4a\kappa^2}{1 + 4b\kappa^2} \end{pmatrix} \cos 2z - \varepsilon \frac{1 - a\kappa^2}{1 + 4b\kappa^2}\begin{pmatrix} 2 \\ 1 \end{pmatrix} \cos 2z \\
&\quad - i\xi \varepsilon \frac{(1 - a\kappa^2)(1 - 4b\kappa^2)}{2(1 + 4b\kappa^2)^2}\begin{pmatrix} 2 \\ 1 \end{pmatrix} \sin 2z + 2i\xi \varepsilon\begin{pmatrix} \frac{A_2}{1 - a\kappa^2} m_0 - \frac{B_2}{1 - a\kappa^2} \frac{1 - 4(3a + b)\kappa^2 - 16ab\kappa^4}{(1 + 4b\kappa^2)^2} \\ \frac{B_2}{1 - a\kappa^2} m_0 - \frac{A_2}{1 - a\kappa^2} \frac{1 - 4(3a + b)\kappa^2 - 16ab\kappa^4}{(1 + 4b\kappa^2)^2} \end{pmatrix} \sin 2z \\
&\quad + \xi^2 \frac{(a + b)\kappa^2(3 - b\kappa^2)}{(1 + b\kappa^2)^3}\begin{pmatrix} 1 \\ 1 \end{pmatrix} \cos z + O\left( \xi^3 + \xi^2 \varepsilon + \varepsilon^2 \right), \\
\mathcal{T} \phi_3 &= i\xi (m_0^2 - 1)\begin{pmatrix} \beta \\ -\alpha \end{pmatrix} - \varepsilon (\beta - \alpha) m_0 (m_0 + 1) \begin{pmatrix} 1 \\ -1 \end{pmatrix} \sin z + \varepsilon \frac{1 - a\kappa^2}{1 + b\kappa^2} \begin{pmatrix} (\beta - \alpha)(m_0 + 1) \\ \beta - \alpha m_0 \end{pmatrix} \sin z\\
&\quad + i\xi \varepsilon \begin{pmatrix} (\beta m_0 - \alpha) m_0 - (\alpha m_0 - \beta) \frac{1 - (3a + b)\kappa^2 - ab\kappa^4}{(1 + b\kappa^2)^2} \\ (\alpha m_0 - \beta) m_0 - (\beta m_0 - \alpha) \frac{1 - (3a + b)\kappa^2 - ab\kappa^4}{(1 + b\kappa^2)^2} \end{pmatrix} \cos z\\
&\quad - i\xi \varepsilon \frac{(1 - a\kappa^2)(1 - b\kappa^2)}{(1 + b\kappa^2)^2}\begin{pmatrix} (\beta - \alpha)(m_0 + 1) \\ \beta - \alpha m_0 \end{pmatrix} \cos z + O(\xi^3 + \xi^2 \varepsilon + \varepsilon^2), \\
\mathcal{T} \phi_4 &= i\xi\begin{pmatrix} \alpha m_0^2 - 2\beta m_0 + \alpha \\ \beta m_0^2 - 2\alpha m_0 + \beta \end{pmatrix} - \varepsilon ((\alpha + \beta) m_0 (m_0 - 1) - \gamma m_0) \begin{pmatrix} 1 \\ -1 \end{pmatrix} \sin z \\
&\quad + \varepsilon \frac{1 - a\kappa^2}{1 + b\kappa^2} \begin{pmatrix} (\alpha + \beta)(m_0 - 1) \\ \beta m_0 - \alpha \end{pmatrix} \sin z - i\xi \varepsilon \frac{(1 - a\kappa^2)(1 - b\kappa^2)}{(1 + b\kappa^2)^2}\begin{pmatrix} (\alpha + \beta)(m_0 - 1) \\ \beta m_0 - \alpha \end{pmatrix} \cos z\\
&\quad + i\xi \varepsilon\begin{pmatrix} (\alpha m_0 - \beta) m_0 - (\alpha - \beta m_0 + \gamma) \frac{1 - (3a + b)\kappa^2 - ab\kappa^4}{(1 + b\kappa^2)^2} \\ (\alpha - \beta m_0 + \gamma) m_0 - (\alpha m_0 - \beta) \frac{1 - (3a + b)\kappa^2 - ab\kappa^4}{(1 + b\kappa^2)^2} \end{pmatrix} \cos z + O\left( \xi^3 + \xi^2 \varepsilon + \varepsilon^2 \right),
\end{align*}
as \(\xi, \varepsilon \to 0 \), where \(m_0, \alpha, \beta, m_2, A_0, A_2, B_0, B_2, \gamma \) are given in \eqref{eq:initial_conditions}, \eqref{eq:coefficients} and \eqref{eq:gamma}.

To proceed, we take the \( L^2(\mathbb{T}) \times L^2(\mathbb{T}) \) inner products of the above and \eqref{eq:phi_functions}, and obtain
%and we make a lengthy and complicated, but explicit, calculation to show that
\begin{align*}
\langle \mathcal{T} \phi_1, \phi_1 \rangle &= \langle \mathcal{T} \phi_2, \phi_2 \rangle = i\xi \frac{2(a + b)\kappa^2}{(1 + b\kappa^2)^2} + O\left( \xi^3 + \xi^2 \varepsilon + \varepsilon^2 \right), \\
\langle \mathcal{T} \phi_1, \phi_2 \rangle &= - \langle \mathcal{T} \phi_2, \phi_1 \rangle = -\xi^2 \frac{(a + b)\kappa^2 (3 - b\kappa^2)}{(1 + b\kappa^2)^3} + O\left( \xi^3 + \xi^2 \varepsilon + \varepsilon^2 \right), \\
\langle \mathcal{T} \phi_1, \phi_3 \rangle &= 2\langle \mathcal{T} \phi_1, \phi_4 \rangle = i\xi \varepsilon \Bigg( -\frac{1 - a\kappa^2}{2}(2\beta m_0 - 2\alpha + \beta - \alpha m_0) \\
&\qquad\qquad + \frac{2(1 - m_0^2)(\alpha^2 B_0 + \beta m_2 m_0 - \alpha m_2 - \alpha \beta A_0)}{\alpha(1 - a\kappa^2)} + \frac{(a + b)\kappa^2 (\alpha + \beta)(m_0 - 1)}{(1 + b\kappa^2)^2} \Bigg) \\
&\qquad\qquad + O\left( \xi^3 + \xi^2 \varepsilon + \varepsilon^2 \right), \\
\langle \mathcal{T} \phi_2, \phi_3 \rangle &= \langle \mathcal{T} \phi_2, \phi_4 \rangle = \langle \mathcal{T} \phi_3, \phi_2 \rangle = 0 + O\left( \xi^3 + \xi^2 \varepsilon + \varepsilon^2 \right), \\
\langle \mathcal{T} \phi_3, \phi_1 \rangle &= i\xi \varepsilon \Bigg( \frac{(1 - a\kappa^2)(1 - b\kappa^2)}{2(1 + b\kappa^2)^2}(2\alpha m_0 - 2\beta + \alpha - \beta m_0) \\
&\qquad\qquad + (\alpha + \beta)(m_0 - 1) \frac{(a + b)\kappa^2}{(1 + b\kappa^2)^2} + \frac{2(1 - m_0^2)(\alpha^2 B_0 + \beta m_2 m_0 - \alpha m_2 - \alpha \beta A_0)}{\alpha(1 - a\kappa^2)} \Bigg) \\
&\qquad\qquad + O\left( \xi^3 + \xi^2 \varepsilon + \varepsilon^2 \right), \\
\langle \mathcal{T} \phi_3, \phi_3 \rangle &= i\xi \bigl((\alpha^2 + \beta^2) m_0 - 2\alpha \beta\bigr)(m_0^2 - 1) + O\left( \xi^3 + \xi^2 \varepsilon + \varepsilon^2 \right), \\
\langle \mathcal{T} \phi_3, \phi_4 \rangle &= \langle \mathcal{T} \phi_4, \phi_3 \rangle = i\xi (m_0^2 - 1)(\alpha^2 - \beta^2) + O\left( \xi^3 + \xi^2 \varepsilon + \varepsilon^2 \right), \\
\langle \mathcal{T} \phi_4, \phi_1 \rangle &= i\xi \varepsilon \Bigg( \bigl((\alpha - \beta)(m_0 + 1) + \gamma \bigr) \frac{(a + b)\kappa^2}{(1 + b\kappa^2)^2} - \frac{(1 - a\kappa^2)(1 - b\kappa^2)}{2(1 + b\kappa^2)^2}(2\beta m_0 - 2\alpha + \alpha m_0 - \beta) \\
&\qquad\qquad + \frac{2\bigl((1 - m_0^2) m_2 (\alpha m_0 - \beta) + (1 + m_0^2)\alpha (\alpha A_0 + \beta B_0) - 2\alpha m_0(\beta A_0 + \alpha B_0)\bigr)}{\alpha(1 - a\kappa^2)} \Bigg) \\
&\qquad\qquad + O\left( \xi^3 + \xi^2 \varepsilon + \varepsilon^2 \right), \\
\langle \mathcal{T} \phi_4, \phi_2 \rangle &= \varepsilon \frac{1 - a\kappa^2}{2(1 + b\kappa^2)} (2\beta m_0 - 2\alpha + \alpha m_0 - \beta) + O\left( \xi^3 + \xi^2 \varepsilon + \varepsilon^2 \right), \\
\intertext{and}
\langle \mathcal{T} \phi_4, \phi_4 \rangle &= i\xi \bigl((\alpha^2 + \beta^2) m_0 (m_0^2 + 3) - 2\alpha \beta (3 m_0^2 + 1)\bigr) + O\left( \xi^3 + \xi^2 \varepsilon + \varepsilon^2 \right),
\end{align*}
as \(\xi, \varepsilon \to 0\), where \(m_0, \alpha, \beta, m_2, A_0, A_2, B_0, B_2, \gamma \) are given in \eqref{eq:initial_conditions}, \eqref{eq:coefficients} and \eqref{eq:gamma}.

Continuingly, we take the $L^2(\mathbb{T}) \times L^2(\mathbb{T})$ inner products of \eqref{eq:phi_functions} to get that
\begin{align*}
\langle \phi_1, \phi_1 \rangle = \langle \phi_2, \phi_2 \rangle &= 1 + O\left( \xi^3 + \xi^2 \varepsilon + \varepsilon^2 \right),\\
\langle \phi_1, \phi_2 \rangle = \langle \phi_2, \phi_1 \rangle &= 0 + O\left( \xi^3 + \xi^2 \varepsilon + \varepsilon^2 \right),\\
\langle \phi_1, \phi_3 \rangle = \langle \phi_3, \phi_1 \rangle &= \varepsilon \left( \frac{1}{2} (\alpha + \beta)(m_0 - 1) + \frac{2(\alpha A_0 - m_2 m_0)}{\alpha(1 - a\kappa^2)} (\beta m_0 - \alpha) \right. \\
&\qquad\qquad \left. + \frac{2(\alpha B_0 - m_2)}{\alpha(1 - a\kappa^2)} (\beta - \alpha m_0) \right) + O\left( \xi^3 + \xi^2 \varepsilon + \varepsilon^2 \right),\\
\langle \phi_1, \phi_4 \rangle = \langle \phi_4, \phi_1 \rangle &= \varepsilon \left( \frac{1}{2} ((\alpha - \beta)(m_0 + 1) + \gamma) + \frac{2(\alpha A_0 - m_2 m_0)}{\alpha(1 - a\kappa^2)} (\alpha m_0 - \beta) \right. \\
&\qquad\qquad \left. + \frac{2(\alpha B_0 - m_2)}{\alpha(1 - a\kappa^2)} (\beta m_0 - \alpha ) \right) + O\left( \xi^3 + \xi^2 \varepsilon + \varepsilon^2 \right),\\
\intertext{and}
\langle \phi_2, \phi_3 \rangle = \langle \phi_3,\phi_2 \rangle = &\langle \phi_2, \phi_4 \rangle = \langle \phi_4, \phi_2 \rangle = \langle \phi_3, \phi_4 \rangle = \langle \phi_4, \phi_3 \rangle = 0 + O\left( \xi^3 + \xi^2 \varepsilon + \varepsilon^2 \right),\\
\langle \phi_3, \phi_3 \rangle = \langle \phi_4, \phi_4 \rangle &= (\alpha^2 + \beta^2)(m_0^2 + 1) - 4\alpha \beta m_0 + O\left( \xi^3 + \xi^2 \varepsilon + \varepsilon^2 \right),
\end{align*}
as \(\xi, \varepsilon \to 0 \), where \(m_0, \alpha, \beta, m_2, A_0, A_2, B_0, B_2, \gamma \) are given in \eqref{eq:initial_conditions}, \eqref{eq:coefficients} and \eqref{eq:gamma}.

Together, \eqref{5.3} becomes
\begin{align}
\mathbf{L}(\xi, \varepsilon) &= \varepsilon \frac{(1 - a\kappa^2)(1 + b\kappa^2)^2}{(a + b)\kappa^2(-2 + a\kappa^2 - b\kappa^2)}
\begin{pmatrix}
0 & 0 & 0 & 0 \\
0 & 0 & 0 & 0 \\
0 & 0 & 0 & 0 \\
0 & 1 & 0 & 0
\end{pmatrix} \notag\\
&\quad + i\xi
\begin{pmatrix}
\frac{2(a + b)\kappa^2}{(1 + b\kappa^2)^2} & 0 & 0 & 0 \\
0 & \frac{2(a + b)\kappa^2}{(1 + b\kappa^2)^2} & 0 & 0 \\
0 & 0 & \frac{9 - 5a\kappa^2 + 4b\kappa^2}{5 + 5b\kappa^2} & - \frac{3}{5} \\
0 & 0 & - \frac{3}{5} & \frac{1 - 5a\kappa^2 - 4b\kappa^2}{5 + 5b\kappa^2}
\end{pmatrix} \notag\\
&\quad + i\xi \varepsilon \ell_1
\begin{pmatrix}
0 & 0 & 2 & 1 \\
0 & 0 & 0 & 0 \\
0 & 0 & 0 & 0 \\
0 & 0 & 0 & 0
\end{pmatrix} - i\xi \varepsilon \ell_2
\begin{pmatrix}
0 & 0 & 0 & 0 \\
0 & 0 & 0 & 0 \\
2\ell_{31} & 0 & 0 & 0 \\
\ell_{41} & 0 & 0 & 0
\end{pmatrix} \notag\\
&\quad + \xi^2 \frac{(a + b)\kappa^2(3 - b\kappa^2)}{(1 + b\kappa^2)^3}
\begin{pmatrix}
0 & 1 & 0 & 0 \\
-1 & 0 & 0 & 0 \\
0 & 0 & 0 & 0 \\
0 & 0 & 0 & 0
\end{pmatrix}
+ O\left( \xi^3 + \xi^2 a + a^2 \right),
\label{eq:L_matrix}
\end{align}
as \(\xi, \varepsilon \to 0 \), where
\begin{align*}
\ell_1 &= \frac{(a + b) \kappa^2}{8 (-3 + a \kappa^2 - 2 b \kappa^2) (1 + b \kappa^2)^5 \left(-2 - 5 b \kappa^2 + a \kappa^2 (5 + 8 b \kappa^2)\right)} \\
&\quad (60 + 264 b \kappa^2 + 407 b^2 \kappa^4 + 383 b^3 \kappa^6 + 205 b^4 \kappa^8 + 43 b^5 \kappa^{10} \\
&\quad - a \kappa^2 (336 + 1338 b \kappa^2 + 1939 b^2 \kappa^4 + 1577 b^3 \kappa^6 + 679 b^4 \kappa^8 + 111 b^5 \kappa^{10}) \\
&\quad + a^2 \kappa^4 (595 + 2133 b \kappa^2 + 2777 b^2 \kappa^4 + 1909 b^3 \kappa^6 + 630 b^4 \kappa^8 + 68 b^5 \kappa^{10}) \\
&\quad - a^3 \kappa^6 (345 + 1079 b \kappa^2 + 1165 b^2 \kappa^4 + 623 b^3 \kappa^6 + 120 b^4 \kappa^8) \\
&\quad + 2 a^4 \kappa^8 (31 + 82 b \kappa^2 + 68 b^2 \kappa^4 + 26 b^3 \kappa^6)), \\
\ell_2 &=\frac{1 + b\kappa^2}{10 (a + b) \kappa^2 (-3 + a \kappa^2 - 2 b \kappa^2) (-2 + a \kappa^2 - b \kappa^2) \bigl(-2 - 5 b \kappa^2 + a \kappa^2 (5 + 8 b \kappa^2)\bigr)}, \\
\ell_{31} &= -12 - 24 b \kappa^2 + 17 b^2 \kappa^4 - 2 b^3 \kappa^6 - 13 b^4 \kappa^8 + 3 a \kappa^2 (28 + 74 b \kappa^2 + 45 b^2 \kappa^4 + 28 b^3 \kappa^6 + 11 b^4 \kappa^8)\\
&\quad - a^2 \kappa^4 (155 + 416 b \kappa^2 + 333 b^2 \kappa^4 + 146 b^3 \kappa^6 + 20 b^4 \kappa^8) + a^3 \kappa^6 (47 + 110 b \kappa^2 + 73 b^2 \kappa^4 + 28 b^3 \kappa^6), \\
\ell_{41} &= -42 + b \kappa^2 + 377 b^2 \kappa^4 + 293 b^3 \kappa^6 + 37 b^4 \kappa^8 + a \kappa^2 (199 + 52 b \kappa^2 - 1010 b^2 \kappa^4 - 726 b^3 \kappa^6 - 97 b^4 \kappa^8)\\
&\quad + a^2 \kappa^4 (-265 - 211 b \kappa^2 + 637 b^2 \kappa^4 + 409 b^3 \kappa^6 + 60 b^4 \kappa^8) \\
&\quad - 2 a^3 \kappa^6 (-36 - 25 b \kappa^2 + 56 b^2 \kappa^4 + 6 b^3 \kappa^6).
\end{align*}
Moreover, \eqref{5.4} becomes
\begin{align}
\mathbf{I}(\xi, \varepsilon) &= \mathbf{I} + \varepsilon \frac{1}{8 (1 + b \kappa^2)^3 \bigl(-2 - 5 b \kappa^2 + a \kappa^2 (5 + 8 b \kappa^2)\bigr)}
\begin{pmatrix}
0 & 0 & h_{13} & h_{14} \\
0 & 0 & 0 & 0 \\
0 & 0 & 0 & 0 \\
0 & 0 & 0 & 0
\end{pmatrix} \notag\\
&\quad + \varepsilon \frac{(1 + b \kappa^2)^3}{10 (a + b)^2 \kappa^4 (-2 + a \kappa^2 - b \kappa^2) \bigl(-2 - 5 b \kappa^2 + a \kappa^2 (5 + 8 b \kappa^2)\bigr)}
\begin{pmatrix}
0 & 0 & 0 & 0 \\
0 & 0 & 0 & 0 \\
h_{31} & 0 & 0 & 0 \\
h_{41} & 0 & 0 & 0
\end{pmatrix} \notag\\
&\quad + O\left( \xi^3 + \xi^2 a + a^2 \right),
\label{eq:I_matrix}
\end{align}
as \(\xi, \varepsilon \to 0 \), where
\begin{align*}
h_{13} &= -\frac{2 - a \kappa^2 + b \kappa^2}{3 - a \kappa^2 + 2 b \kappa^2} (3 - 9 b \kappa^2 - 47 b^2 \kappa^4 - 17 b^3 \kappa^6 - 3 a \kappa^2 (11 + 17 b \kappa^2 - 7 b^2 \kappa^4 + 5 b^3 \kappa^6) \\
&\quad + 2 a^2 \kappa^4 (31 + 63 b \kappa^2 + 39 b^2 \kappa^4 + 34 b^3 \kappa^6) + 2 a^3 \kappa^6 (2 + 21 b \kappa^2 + 28 b^2 \kappa^4)),\\
h_{14} &=-6 - 11 b \kappa^2 + 12 b^2 \kappa^4 + 8 b^3 \kappa^6 + a \kappa^2 (37 + 81 b \kappa^2 + 12 b^2 \kappa^4 - 5 b^3 \kappa^6) \\
&\quad - 3 a^2 \kappa^4 (21 + 47 b \kappa^2 + 21 b^2 \kappa^4 + 4 b^3 \kappa^6) + a^3 \kappa^6 (23 + 44 b \kappa^2 + 12 b^2 \kappa^4),\\
h_{31} &= \frac{1}{3 - a \kappa^2 + 2 b \kappa^2}(3 - 9 b \kappa^2 - 47 b^2 \kappa^4 - 17 b^3 \kappa^6 - 3 a \kappa^2 (11 + 17 b \kappa^2 - 7 b^2 \kappa^4 + 5 b^3 \kappa^6))\\
&\quad + 2 a^2 \kappa^4 (31 + 63 b \kappa^2 + 39 b^2 \kappa^4 + 34 b^3 \kappa^6) + 2 a^3 \kappa^6 (2 + 21 b \kappa^2 + 28 b^2 \kappa^4), \\
h_{41} &= 3 + 4 b \kappa^2 - 8 b^2 \kappa^4 + a \kappa^2 (-17 - 30 b \kappa^2 + 5 b^2 \kappa^4) + a^2 \kappa^4 (23 + 44 b \kappa^2 + 12 b^2 \kappa^4),
\end{align*}
where \(\mathbf{I}\) means the \(4 \times 4\) identity matrix. Note that the matrix entries are explicit functions of $a$, $b$, $\kappa$. The lengthy expressions concerning \eqref{eq:L_matrix} and \eqref{eq:I_matrix} were performed with the aid of Mathematica.

Subsequently, the attention now is turned to the roots of the characteristic polynomial
\[
\det(\mathbf{L} - \lambda\mathbf{I})(\xi, \varepsilon; \kappa) = p_4(\xi, \varepsilon; \kappa)\lambda^4 + i p_3(\xi, \varepsilon; \kappa)\lambda^3 + p_2(\xi, \varepsilon; \kappa)\lambda^2 + i p_1(\xi, \varepsilon; \kappa)\lambda + p_0(\xi, \varepsilon; \kappa)
\]
for \(\xi\), \(|\varepsilon|\) sufficiently small, where \(\mathbf{L}\) and \(\mathbf{I}\) are given in \eqref{eq:L_matrix} and \eqref{eq:I_matrix}. One can find details in \cite[Section 3.7]{Hur4}, \cite[Section 3.3]{Hur1} and \cite[Proposition 5.1]{Haragus} and here we just present the key points.

%Note that \(p_0, p_1, \ldots, p_4\) depend analytically on \(\xi\), \(\varepsilon\) for any \(\xi > 0\) and \(|\varepsilon|\) sufficiently small. Recall Lemma \ref{le3.2}, we obtain that \(p_0, p_1, \ldots, p_4\) are real-valued, and that \(p_1\) and \(p_3\) are even in \(\xi\), whereas \(p_0, p_2\), and \(p_4\) are odd. Moreover, the spectrum of \(\mathcal{T}(\xi, \varepsilon)\) remains invariant under \(\varepsilon \mapsto -\varepsilon\) by \eqref{2.6} for any \(\xi \in [0, 1/2]\), \(|\varepsilon|\) sufficiently small. Hence, \(p_0, p_1, \ldots, p_4\) are even in \(\varepsilon\).

Note that for \(\xi > 0\) and \(\xi \to 0\), \(
p_k(\xi, \varepsilon; \kappa) := \xi^{4-k} q_k(\xi, \varepsilon; \kappa) \text{ for } k = 0, 1, \dots, 4\). Hence, we may write that
\begin{align}
\det&(\mathbf{L} - (-i\xi)\lambda\mathbf{I})(\xi, \varepsilon; \kappa)\notag\\
&=\xi^4\bigl(q_4(\xi, \varepsilon; \kappa)\lambda^4 - q_3(\xi, \varepsilon; \kappa)\lambda^3 - q_2(\xi, \varepsilon; \kappa)\lambda^2 + q_1(\xi, \varepsilon; \kappa)\lambda + q_0(\xi, \varepsilon; \kappa)\bigr),
\label{eq:characteristic_polynomial}
\end{align}
where \(q_0, q_1, \dots, q_4\) are real-valued and depend analytically on \(\xi\), \(\varepsilon\) for any \(\xi > 0\) and \(|\varepsilon|\) sufficiently small. Moreover, they are even both in \(\xi\) and \(\varepsilon\).

Let
\begin{align*}
\Delta_0 &= 256q_4^3 q_0^3 - 192q_4^2 q_3 q_1 q_0^2 - 128q_4^2 q_2^2 q_0^2 + 144q_4^2 q_2 q_1^2 q_0 - 27q_4^2 q_1^4 \\
&\quad + 144q_4 q_3^2 q_2 q_0^2 - 6q_4 q_3^2 q_1^2 q_0 - 80q_4 q_3 q_2^2 q_1 q_0 + 18q_4 q_3 q_2 q_1^3 + 16q_4 q_2^4 q_0 \\
&\quad - 4q_4 q_2^2 q_1^2 - 27q_3^4 q_0^2 + 18q_3^3 q_2 q_1 q_0 - 4q_3^3 q_1^3 - 4q_3^2 q_2^3 q_0 + q_3^2 q_2^2 q_1^2,
\end{align*}
and
\[
\Delta_1 = -8q_4 q_2 - 3q_3^2, \qquad \Delta_2 = 64q_4^3 q_0 - 16q_4^2 q_2^2 - 16q_4 q_3^2 q_2 + 16q_4^2 q_3 q_1 - 3q_4^4.
\]
%If \(\Delta_0 < 0\), then the roots of \(q\) are distinct, two real and two complex. If \(\Delta_0 > 0\) and \(\Delta_1 \geq 0\), then the roots are distinct and complex. If \(\Delta_0 > 0\) and if \(\Delta_1 < 0\), \(\Delta_2 > 0\), then the roots of \(q\) are distinct and complex. If \(\Delta_0 > 0\) and if \(\Delta_1 < 0\), \(\Delta_2 < 0\), on the other hand, then the roots are distinct and real. If \(\Delta_0 = 0\), then at least two roots are equal; see Ref. 22, for instance, for a complete proof.
Noting that $\Delta_0$, $\Delta_1$, and $\Delta_2$ are even in \(\xi \text{ and } \varepsilon \), we may write
\[
\Delta_0(\xi, \varepsilon; \kappa) =: \Delta_0(\xi, 0; \kappa) + \varepsilon^2 \Delta(\kappa) + O(\varepsilon^2 (\xi^2 + \varepsilon^2)),
\]
and
\[
\Delta_1(\xi, \varepsilon; \kappa) = \Delta_1(\xi, 0; \kappa) + O(\varepsilon^2), \quad \Delta_2(\xi, \varepsilon; \kappa) = \Delta_2(\xi, 0; \kappa) + O(\varepsilon^2),
\]
as \( \varepsilon \to 0 \) for any \( \xi > 0 \) and sufficiently small for any \( \kappa > 0 \). By means of \eqref{eq:L_matrix}-\eqref{eq:characteristic_polynomial}, a Mathematica calculation reveals that
\begin{align*}
\Delta_0(\xi, 0; \kappa) &= \frac{16 (a + b)^6 \kappa^{12} (-3 + b \kappa^2)^2 (3 + b \kappa^2)^4 \left(2 + b \kappa^2 + b^2 \kappa^4 - a \kappa^2 (3 + b \kappa^2)\right)^4}{(1 + b \kappa^2)^{22}}\xi^2 + O(\xi^4) > 0,\\
\Delta_1(\xi, 0; \kappa) &= -\frac{4\left(2 + 8 b\kappa^2 + 12b^2\kappa^4 + 8b^3\kappa^6 + 2b^4\kappa^8 + \left(a\kappa^2(3 + b\kappa^2) + (b\kappa^2 - 1) \right)^2\right)}{(1 + b\kappa^2)^4} + O(\xi^2) < 0, \\
\Delta_2(\xi, 0; \kappa) &= -\frac{16\left(1 + 4 b\kappa^2 + 6 b^2\kappa^4 + 4b^3\kappa^6 + b^4\kappa^8 + 2 \left(a\kappa^2(3 + b\kappa^2) + (b\kappa^2 - 1) \right)^2\right)}{(1 + b\kappa^2)^4} + O(\xi^2) < 0,
\end{align*}
and
\begin{equation}\label{Delta}
\Delta(\kappa) = \frac{2 (a + b)^4 \kappa^8 (-1 + a \kappa^2)^2 (-3 + b \kappa^2)(3 + b \kappa^2)^3  g(\kappa, a, b)}
{(1 + b \kappa^2)^{19} \left(-2 - 5 b \kappa^2 + a \kappa^2 (5 + 8 b \kappa^2)\right)},
\end{equation}
as $\xi \to 0$ for any $\kappa > 0$, where
\begin{align*}
g(\kappa, a, b) &= (2 + b \kappa^2 + b^2 \kappa^4 - a \kappa^2 (3 + b \kappa^2))^3 \bigl(18 + 93 b \kappa^2 + 147 b^2 \kappa^4 + 99 b^3 \kappa^6 + 43 b^4 \kappa^8\\
&\quad - a \kappa^2 (63 + 285 b \kappa^2 + 389 b^2 \kappa^4 + 203 b^3 \kappa^6 + 68 b^4 \kappa^8)\\
&\quad + 4 a^2 \kappa^4 (12 + 49 b \kappa^2 + 54 b^2 \kappa^4 + 13 b^3 \kappa^6)\bigr) > 0.
\end{align*}
The results in \cite[Theorem B.1]{Hur2} tell us that if \(\Delta_0(\xi, \varepsilon; \kappa) < 0\), then the roots of \(q\) are distinct, two real and two complex. If \(\Delta_0(\xi, \varepsilon; \kappa) > 0\), \(\Delta_1(\xi, \varepsilon; \kappa) < 0\) and \(\Delta_2(\xi, \varepsilon; \kappa) < 0\), then \(q\) has four real roots. This, coupled with the foregoing discussion, shows that the modulational stability or instability is determined by the sign of \( \Delta(\kappa) \). In fact, if \( \Delta(\kappa) < 0\), then \(\Delta_0(\xi, \varepsilon; \kappa) < 0\) for \(\xi > 0\) and sufficiently small, depending on fixed \( |\varepsilon| \) sufficiently small, implying modulational instability, whereas if \( \Delta(\kappa) > 0\), then \(\Delta_0(\xi, \varepsilon; \kappa) > 0\) for \(\xi > 0\) and \( \xi, |\varepsilon|\) sufficiently small, implying modulational stability.

The expression for \(\Delta(\kappa)\) in \eqref{Delta} shows that its sign is determined by $b\kappa^2 - 3$. Thus, if $b\kappa^2 - 3>0$, then for sufficiently small amplitude, the $2\pi/\kappa$-periodic wave train of \eqref{2.1} is modulationally unstable. Otherwise, it is modulationally stable. This completes the proof.
%Based on the above analysis, for equation \eqref{Delta}, we can obtain that when $b\kappa^2 - 3 > 0$, that is, \( \Delta(\kappa) < 0 \), the system \eqref{2.1} is modulationally unstable. Otherwise, it is modulationally stable to square integrable perturbations in the vicinity of the origin in \(\mathbb{C}\).
\end{proof}

\section{Conclusion}

We have studied the existence and modulational instability, as well as spectral stability, of small amplitude periodic traveling waves of the Boussinesq `abcd' system \eqref{1.1} with $a = c < 0$ and $b = d > 0$. Utilizing the implicit function theorem and the Lyapunov-Schmidt reduction, we establish the existence of a family of small-amplitude periodic traveling waves for \eqref{2.1} and provide a parameterized representation of these waves. To study the spectral stability of the underlying waves, we first establish the spectral stability of the limiting equilibrium solution. In this case, the associated linear operator has constant coefficients, allowing for an explicit computation of its spectrum, which is given by a one-parameter family of purely imaginary eigenvalues. In the bifurcation from the equilibrium to nearby small-amplitude periodic waves, we exploit the symmetry of the spectrum, which implies that eigenvalues can bifurcate from the imaginary axis only after a collision. As a first preliminary result, we show that if $b\kappa^2<3$, eigenvalues of the limiting equilibrium state can only collide at the origin; hence modulational instability is the only possible type (see below Remark 4.2). We then show that, near the origin in the spectral plane, the entire spectrum of the linearization about a sufficiently small $2\pi/\kappa$-periodic traveling wave solution with $b\kappa^2<3$ is confined to the imaginary axis. Consequently, such waves are modulationally stable and therefore spectrally stable. Conversely, in the regime $b\kappa^2 > 3$, the spectrum contains two real eigenvalues, indicating modulational instability of the underlying wave.

We conclude the paper with a brief outlook. A natural next step is to extend the analysis to the more general parameter regime $b = d > 0, a,c < 0$. We note that the restriction $a=c$ in the present work is imposed primarily to facilitate the construction of a basis for \( \mathcal{T}(\xi, \varepsilon) \); this assumption is expected to be removable by adapting Kato's perturbed basis approach employed in \cite{Berti1,ma2024,S}, in which case we expect the unstable eigenvalues near zero to form a figure-8 structure. Another promising direction is the study of transverse instability of longitudinal periodic waves, as also mentioned in \cite{LS}. Understanding the stability properties of these profiles under transverse perturbations would be of considerable interest.

\appendix
\section{Small-ampltude expansion}\label{app A}
In this section, we give the details on small-amplitude expansions of \eqref{eq:whole_system}. For a fixed \(\kappa > 0\), \( \eta(\varepsilon; d_1, d_2)(\cdot), u(\varepsilon; d_1, d_2)(\cdot) \) are \( 2\pi \)-periodic, even and smooth in its argument, and \( m(\varepsilon; d_1, d_2) \) is even in \( \varepsilon \); \( \eta(\varepsilon; d_1, d_2)(\cdot), u(\varepsilon; d_1, d_2)(\cdot) \) and \( m(\varepsilon; d_1, d_2) \) depend analytically on \( \varepsilon, \) \( d_1 \), \( d_2 \). Hence, they can be expanded as
\begin{align*}
\eta(\varepsilon; d_1, d_2)(z) &= \eta_0(d_1, d_2) + \varepsilon(1 + \eta_0(d_1, d_2) - a\kappa^2) \cos z \\
&\quad + \varepsilon^2 \eta_2(z) + \varepsilon^3 \eta_3(z) + O\left(\varepsilon^4 + \varepsilon^2(d_1 + d_2) + \varepsilon(d_1 + d_2)^2 \right), \\
u(\varepsilon; d_1, d_2)(z) &= u_0(d_1, d_2) + \varepsilon(m_0 (d_1, d_2) - u_0 (d_1, d_2) + b \kappa^2 m_0 (d_1, d_2)) \cos z \\
&\quad + \varepsilon^2 u_2(z) + \varepsilon^3 u_3(z) + O\left(\varepsilon^4 + \varepsilon^2(d_1 + d_2) + \varepsilon(d_1 + d_2)^2\right),
\end{align*}
and
\begin{align*}
m(\varepsilon; d_1, d_2) = m_0(d_1, d_2) + \varepsilon^2 m_2 + O\left(\varepsilon^4 + \varepsilon^2(d_1 + d_2) + \varepsilon(d_1 + d_2)^2\right)
\end{align*}
as \( \varepsilon, d_1, d_2 \to 0 \), where $\eta_0$, $u_0$ and $m_0$ are in \eqref{eq:initial_conditions}. Here we remark that \( \eta_2, u_2, \eta_3, u_3 \), and $m_2$ do not depend on \( d_1 \) and \( d_2 \), whereas \( \eta_0, u_0 \) and \( m_0 \) do.
In the subsequent discussions, the attention is restricted to \( \varepsilon \in \mathbb{R} \) and \( |\varepsilon| \) sufficiently small, \( d_1 = d_2 = 0 \), and the calculation of the spectrum of the corresponding linearized operator is performed up to the order of \( \varepsilon \). For this purpose, it is required that solutions be calculated explicitly only up to terms of orders \( \varepsilon^2 \) and \( \varepsilon d_1, \varepsilon d_2 \).
%In the following sections, we restrict the attention to \( \varepsilon \in \mathbb{R} \) and \( |\varepsilon| \) sufficiently small, \( d_1 = d_2 = 0 \), and we calculate the spectrum of the associated linearized operator up to the order of \( \varepsilon \). For the purpose, it suffices to calculate solutions explicitly up to terms of orders \( \varepsilon^2 \) and \( \varepsilon d_1, \varepsilon d_2 \).

Substituting the above into \eqref{2.3} and recalling that \( \eta_0, u_0 \), and \( m_0 \) solve \eqref{2.3}, then we make an explicit calculation to arrive, at the order of \( \varepsilon \), at
\begin{align*}
- ( 1 + b\kappa^2 ) m_0 (1 + \eta_0 - a\kappa^2) \cos z + (1 - a\kappa^2) ( m_0 - u_0 + b\kappa^2 m_0) \cos z &= 0, \\
- ( 1 + b\kappa^2 ) m_0 ( m_0 - u_0 + b\kappa^2 m_0) \cos z + (1 - a\kappa^2) (1 + \eta_0 - a\kappa^2) \cos z  &= 0.
\end{align*}
This holds up to terms of orders $d_1$ and $d_2$ by \eqref{eq:m0}, \eqref{eq:alpha_beta} and \eqref{2.10}, \eqref{2.13}.

To proceed, we assume \( d_1 = d_2 = 0 \), and hence, \( \eta_0 = u_0 = 0 \) and \( m_0 = \frac{1 - a\kappa^2}{1 + b\kappa^2} \) by \eqref{eq:initial_conditions}. At the order of \(  \varepsilon^2 \), we gather
\begin{align*}
-m_0 \eta_2 + u_2 + (1 - a \kappa^2)(m_0 + b \kappa^2 m_0) \cos^2 z + a \kappa^2 u_2'' + b \kappa^2 m_0 \eta_2'' &= 0, \\
-m_0 u_2 + \eta_2 + \frac{1}{2} (m_0 + b \kappa^2 m_0)^2 + a \kappa^2 \eta_2'' + b \kappa^2 m_0 u_2'' &= 0.
\end{align*}
An explicit calculation leads to
\[
\eta_2(z) = A_0 + A_2 \cos 2z \quad \text{and} \quad u_2(z) = B_0 + B_2 \cos 2z,
\]
where \( A_0, A_2, B_0, B_2 \) are given in \eqref{eq:coefficients}. Continuing at the order of  $\varepsilon^3$, we find \( m_2 = \frac{2 B_0 + B_2}{2(1 + b\kappa^2)} +  \frac{m_0 (2A_0 + A_2)}{4 (1 - a\kappa^2)} \). This completes the expansions of \eqref{eq:whole_system}.
\section{Calculation of \eqref{eq:commutator}}\label{app B}
Define the operator $T_\xi := (\partial_z + i\xi)(1 - b\kappa^2(\partial_z + i\xi)^2)^{-1}$. Applying $T_\xi$ to $e^{inz}$ yields
\begin{equation}\label{B.2}
\begin{aligned}
T_\xi e^{inz} &= (\partial_z + i\xi)(1 - b\kappa^2(\partial_z + i\xi)^2)^{-1} e^{inz}\\
&= i\left( \frac{n}{1 + b\kappa^2 n^2} + \frac{1 - b\kappa^2 n^2}{(1 + b\kappa^2 n^2)^2} \xi \right) e^{inz} + O(\xi^2),
\end{aligned}
\end{equation}
where the latter equality follows from Taylor expansion. On the other hand, a direct Baker–Campbell–Hausdorff expansion of \(T_\xi \) with respect to $\xi$ leads to
\begin{align*}
T_\xi &= T_0 + i\xi [T_0, z] + O(\xi^2) \\
&= \partial_z (1 - b\kappa^2 \partial_z^2)^{-1} + i\xi [\partial_z (1 - b\kappa^2 \partial_z^2)^{-1}, z] + O(\xi^2),
\end{align*}
as \(\xi \to 0 \). Hence,
\begin{equation}\label{B.3}
T_\xi e^{inz} = i \frac{n}{1 + b\kappa^2 n^2} e^{inz} + i\xi [\partial_z (1 - b\kappa^2 \partial_z^2)^{-1}, z]e^{inz} + O(\xi^2).
\end{equation}
Comparing \eqref{B.2} and \eqref{B.3} yields
\[
[\partial_z (1 - b\kappa^2 \partial_z^2)^{-1}, z] e^{inz} = \frac{1 - b\kappa^2 n^2}{(1 + b\kappa^2 n^2)^2} e^{inz}.
\]
This gives \eqref{eq:commutator}.

\vspace{0.5cm}
\noindent {\bf Acknowledgements}
The work of L. F is partially supported by Tianyuan Fund for Mathematics of the National Natural Science Foundation of China (Grant No. 12426607) and the Natural Science Foundation of Henan Province of China (Grant No. 252300421218).

\vspace{0.5cm}
\noindent {\bf Conflict of interest}
The authors declare that there is no conflict of interest.

\vspace{0.5cm}
\noindent {\bf Data Availability}
There is no data associated to this work.

\bibliographystyle{siam}
%\bibliography{bKP}

\end{document}